\documentclass[11pt,oneside]{amsart}
\usepackage{amsmath}
\usepackage{amssymb}
\usepackage{eucal}
\usepackage{amsthm}
\usepackage{amscd}
\usepackage{hyperref}
\usepackage{soul}
\usepackage{url}
\usepackage{skull}
\usepackage{mathrsfs}
\usepackage{enumerate}

\usepackage{tikz}
\usepackage{tikz-cd}

\usepackage{amssymb}
\usepackage[]{amsmath, amsthm, amsfonts,graphicx, amscd}
\usepackage{forest}
\usepackage{mdframed}
\usepackage{framed}

\newcommand{\acl}{\operatorname{acl}}
\newcommand{\dcl}{\operatorname{dcl}}

\newtheorem{thm}{Theorem}[section]

\newtheorem {fact}[thm]{Fact}

\newtheorem{prop}[thm]{Proposition}
\newtheorem{cor}[thm]{Corollary}

\newtheorem {lem}[thm]{Lemma}

\theoremstyle{remark}
\newtheorem{rem}[thm]{Remark}

\newtheorem{np*}{Non-Proof}

\theoremstyle{definition}
\newtheorem{defn}[thm]{Definition}

\theoremstyle{plain}

\def\Ind{\setbox0=\hbox{$x$}\kern\wd0\hbox to 0pt{\hss$\mid$\hss} \lower.9\ht0\hbox to 0pt{\hss$\smile$\hss}\kern\wd0}
\def\Notind{\setbox0=\hbox{$x$}\kern\wd0\hbox to 0pt{\mathchardef \nn=12854\hss$\nn$\kern1.4\wd0\hss}\hbox to 0pt{\hss$\mid$\hss}\lower.9\ht0 \hbox to 0pt{\hss$\smile$\hss}\kern\wd0}
\def\ind{\mathop{\mathpalette\Ind{}}}

\numberwithin{equation}{section}

\def\trdeg{\operatorname{trdeg}}
\def\ord{\operatorname{ord}}

\newcommand{\mc}{\mathcal }

\newcommand{\QQ}{\mathbb Q}

\newcommand{\CC}{\mathbb C}

\newcommand{\tp}{\operatorname{tp}}

\newcommand{\ol}{\overline}

\providecommand{\loc}{\operatorname{loc}}
\providecommand{\acl}{\operatorname{acl}}
\providecommand{\dcl}{\operatorname{dcl}}
\providecommand{\tp}{\operatorname{tp}}

\title[A new stable field]{A new stable field}
\date{December 18, 2026}

\author[G. Conant]{G. Conant}

\address{Department of Mathematics, Statistics, and Computer Science\\
University of Illinois Chicago}
\email{gconant@uic.edu}%

\author[J. Freitag]{J. Freitag}

\email{jfreitag@uic.edu}

\author[C. Terry]{C. Terry}

\email{caterry@uic.edu}

\author[C.-M. Tran]{C.-M. Tran}

\address{Department of Mathematics\\
National University of Singapore,
Singapore}
\email{trancm@nus.edu.sg}

\author[E. Walsberg]{E. Walsberg}

\address{Universit\"at Wien, Institut f\"ur Mathematik, Kurt G\"odel Research Center, Austria}
\email{erik.walsberg@gmail.com}

\author[J. Ye]{J. Ye}

\address{Department of Mathematics\\
The University of Hong Kong,
Pokfulam, Hong Kong}
\email{jinheye@hku.hk}

\begin{document}

\begin{abstract}
We construct a stable field of characteristic $0$ which is not algebraically closed.  The construction was obtained using GPT 6.3 and is conditional on OpenAI's recently announced proof of the geometric Lang conjecture. 
\end{abstract}

\maketitle

\section{Introduction}
The \emph{stable fields conjecture} is a longstanding problem in model theory, which asserts that any infinite field with a stable theory (in the language of rings) is separably closed. This conjecture arose from early work establishing stability of algebraically closed fields (shown by Morley \cite{Morley1965}) and imperfect separably closed fields (due to Macintyre, Shelah, and Wood \cite{Shelah1975,Wood1979}). The stable fields conjecture is known to hold for many classes of fields, including the following cases  (years correspond to arXiv preprints where available):
\begin{enumerate}[$(1)$]
\item Macintyre 1971 \cite{Macintyre1971}: Infinite $\omega$-stable fields are algebraically closed.
\item Cherlin \& Shelah 1980 \cite{CherlinShelah1980}: Infinite superstable fields are algebraically closed.
\item Duret 1980 \cite{Duret1980}: Stable PAC fields are separably closed.
\item Poizat 1983 \cite{Poizat}: Infinite stable bounded fields are separably closed.
\item Shelah 2005 \cite{ShelahStronglyDependent}: Infinite strongly$^+$ stable fields are algebraically closed.
\item Krupi\'{n}ski \& Pillay 2009 \cite{KrupinskiPillay2011}: Infinite stable fields of weight $1$ are separably closed.
\item Halevi \& Palac\'{i}n 2017 \cite{HaleviPalacin2019}: Infinite finite dp-rank stable fields  are algebraically closed.
\item Johnson, Tran, Walsberg, \& Ye 2020 \cite{JTWY}: Large stable fields are separably closed.
\item Johnson and Ye 2026 \cite{JohnsonYe2026}: Infinite strongly stable fields are algebraically closed.
\end{enumerate}
Most recently, a subset of the present authors obtained a proof for stable fields of positive characteristic, using AI \cite{CFTY}. A more extensive literature review  can be found in \cite{CFTY}.   

In this paper, we show that the stable fields conjecture has a counterexample in characteristic $0$.

\begin{thm}\label{thm:mainintro}
There is an infinite stable field $K$  of characteristic $0$ which is not algebraically closed. In fact, $K$ has infinitely many quadratic extensions.
\end{thm}

 The construction of $K$ is reminiscent of the construction of curve-excluding fields ($C$XF) by Johnson and Ye \cite{JY}. In the $C\mathrm{XF}$ case, one adjoins generic points subject to the condition that a fixed curve $C$ of genus at least two has no rational points. Here the construction of $K$ starts with $\ol{\QQ}$, over which every curve already has rational points. At each stage of the construction, we require that no curve of genus at least two over the current field acquires a \emph{new} point. More generally, we require that no positive-dimensional variety of general type over the current field acquires a \emph{generic} point. At the same time, we adjoin independent generic points of all varieties allowed under these requirements (such varieties are called \emph{admissible}; see Section \ref{sec:KC}). Finally,  we take the union over $\omega$ stages to obtain our field $K$. 

For  instance,  a generic point $t$ of the affine line will be adjoined at the first stage. The field $\ol{\QQ}(t)$ remains relatively algebraically closed in $K$, so the elements $t-c$ for $c\in\ol{\QQ}$ remain in distinct square classes in $K$. Hence the field has infintely many quadratic extensions.  The proof of stability of $K$ uses the geometric Lang conjecture, for which OpenAI has recently announced a proof~\cite{O}. It turns out that this result is equivalent to the statement that \emph{admissible field extensions} (Definition  \ref{def:AFE}) form an elementary class in the language of pairs of fields;  see Proposition~\ref{strongpairs} and the subsequent remark.

The field-theoretic construction we employ has other precedents in the literature. Geyer and Jarden~\cite[Lemma~2.5]{GJ} construct a weakly PAC extension of a given countable field by successively adjoining generic points of varieties which are rational or birational to abelian varieties. A key feature of their construction is that no curve of genus at least two defined over the original field acquires any new rational points. Srinivasan~\cite{Srinivasan} calls extensions satisfying this latter condition \emph{good} and uses a tower of good extensions to construct a field which is not large but has a quadratic extension which is PAC. Our notion of an admissible extension can be viewed as a higher-dimensional analogue of a good extension, where we seek to avoid adjoining generic points of positive-dimensional varieties of general type.

One might  ask why a construction like ours works in characteristic zero, but not in characteristic $p$. The reason is that in positive characteristic, the central notion of varieties we consider, namely, admissibility, is not even preserved under products. Indeed, the affine line is admissible by L\"uroth's theorem, but the affine plane rationally dominates the Fermat surface of degree $p^r+1$ by \cite[Theorem III]{SK}, which is of general type when $p^r\geq4$.

Theorem \ref{thm:mainintro} opens up new possibilities for studying the structure of stable fields of characteristic $0$. For example, by modifying our  onstruction, one can show that there are continuum many pairwise distinct theories of stable fields of characteristic $0$. More precisely, given a countable graph $\Gamma$ one can construct a countable field $K(\Gamma)$ of characteristic $0$ with the following properties:
\begin{enumerate}
\item $\Gamma$ is definable in $K(\Gamma)$ without parameters.
\item $K(\Gamma)$ is stable if and only if $\Gamma$ is stable.
\item Given another graph $\Gamma'$, $K(\Gamma)\equiv K(\Gamma')$ if and only if $\Gamma\equiv\Gamma'$.
\end{enumerate}
In fact, this construction is flexible enough to allow the preservation of many combinatorial dividing lines in model theory. These results and their consequences will be investigated in  future work. The authors welcome (and will seek out) others interested in the human understanding of these discoveries.

\subsection*{AI Use}
The results of this paper were obtained using GPT Astra. Following the earlier work from \cite{CFTY}, we began investigating the question of whether a stable field of characteristic $0$ is even just quadratically closed. This generated many discussions and partial results on what a non-quadratically closed stable field might have to look like. Shortly after the release of GPT 6.3,  we obtained the counterexample presented here, but conditional on the geometric Lang conjecture. The following day, OpenAI announced a proof of this conjecture from their internal model \cite{O}. 
ChatGPT and Claude were also used for literature searches,  proofreading, and cosmetic editing. 

\subsection*{Acknowledgements} GC was  supported by NSF grant DMS-2452816. JF was supported by NSF grants DMS-2452197 and DMS-2554149. CT was  supported by NSF CAREER Award DMS-2509647 and a Sloan Research Fellowship. GC and CT acknowledge OpenAI for providing complimentary access to ChatGPT through the ChatGPT for Academic Researchers program.

\section{General type and our construction} \label{sec:??}

In this section, we will construct the field $K$ from Theorem \ref{thm:mainintro}. Recall from the brief description in the introduction that this will be done in infinitely many stages. At each stage, we add new generic points on certain varieties, while avoiding others, based on the concept of \emph{admissibility}, which we define below. This definition  requires  several notions from algebraic geometry, which we will now discuss  with the model theorist in mind.

Throughout the paper, all fields have characteristic $0$.

\subsection{Kodaira dimension, general type, and $m$-canonical maps}

We work in a sufficiently saturated model $\mc U$ of $\mathrm{ACF}_0$. Let $k$ be an algebraically closed subfield. Suppose $X$ is a smooth projective variety over $k$ of dimension $n$. We need to explain the notion of $X$ being of \emph{general type}, since it will be used extensively in our proofs. This will be done by way of Kodaira dimension, which we define next starting from basic principles.

Let $a$ be a generic point on $X$ over $k$.  We work in affine charts, so that $k(X)$ is identified with $k(a)$.

\begin{rem}\label{rem:phi-to-b}
Given a tuple $b=(b_1,\ldots,b_r)$ from $\dcl(ka)=k(a)$, write each $b_i$ as $f_i(a)$ for some $f_i\in k(X)$ and define $\phi_b\colon X\dashrightarrow \mathbb{A}^r$ so that $\phi_b(x)=(f_1(x),\ldots,f_r(x))$. This gives a bijective correspondence between $r$-tuples from $\dcl(ka)$ and rational maps over $k$ from $X$ to affine space.  Moreover, $\phi_b$ is generically finite onto its image if and only if $a\in\acl(kb)$, and $\phi_b$ is birational onto its image if and only if $a\in\dcl(kb)$. The same observations apply to rational maps to projective space by working in affine charts.  
\end{rem}

Note that in the context of the previous remark, if $b$ is a tuple from $\dcl(ka)$ then we have
\[
\text{trdeg}_k k(b)=\dim\overline{\phi_b(X)}.
\]
Moreover,  $\dim X$ is the maximum of these dimensions over all $b$ (with the maximum witnessed by choosing $b$ to be $a$ itself). To define the Kodaira dimension of $X$, we will restrict this maximum to a specific collection of rational maps, called \emph{$m$-canonical maps} for $m>0$. These maps are defined using canonical differential forms as follows.

First recall that the space $\Omega^1_{k(X)/k}$ of K\"ahler differentials  is the vector space over $k(X)$ generated by formal symbols $du$ for $u\in k(X)$, modulo the relations determined by additivity, the Leibniz rule, and $dc=0$ for $c\in k$. For $u_i\in k(X)$,
\[
  \dim_{k(X)}\langle du_1,\ldots,du_l\rangle =\operatorname{trdeg}_k k(u_1,\ldots,u_l).
\]
Given a transcendence basis $t_1,\ldots,t_n$ of $k(X)/k$, every element in $ \bigwedge^n\Omega^1_{k(X)/k}$ is of the form $f\,dt_1\wedge\cdots\wedge dt_n$ for some $f\in k(X)$. Given an integer $m>0$, an \emph{$m$-canonical form} is an expression of the form
\[
                   f\,(dt_1\wedge\cdots\wedge dt_n)^{\otimes m}.
\]
We will need  the following observation  about how these expressions behave under a change of transcendence basis.

\begin{rem}\label{rem:COB}
If $u_1,\ldots,u_n$
is another transcendence basis of $k(X)/k$ then, writing $ du_i=\sum_{j=1}^n a_{ij}\,dt_j$, we have $du_1\wedge\cdots\wedge du_n
 =\det(a_{ij})\,dt_1\wedge\cdots\wedge dt_n$. More generally, given $m>0$,
 \[
(du_1\wedge\cdots\wedge du_n)^{\otimes m} =\det(a_{ij})^m\,(dt_1\wedge\cdots\wedge dt_n)^{\otimes m}.
 \]
 \end{rem}

We say that an $m$-canonical form is \emph{regular} at a point $x \in X$ if the coefficient $f$ is regular at $x$ when we take the basis $t_i$ to be local coordinates at $x$. Note that this is independent of the choice of  coordinates since, in Remark \ref{rem:COB}, the  determinant of a change of local coordinates is regular and nonvanishing at the point (so multiplying or dividing by a power of this determinant preserves regularity).

Now fix some $m>0$. The everywhere-regular $m$-canonical forms constitute a finite-dimensional $k$-vector space denoted $H^0 (X, \omega _X ^ {\otimes m })$.\footnote{In this notation, $\omega_X$ is the \emph{canonical bundle} of $X$.} If this space is nonzero,  then we can define the \emph{$m$-canonical map} $\phi_m: X \dashrightarrow \mathbb{P}^{r}$ by choosing a basis $s_0,\ldots,s_r$ of $H^0 (X, \omega _X ^ {\otimes m })$  and defining, for $x\in X$,
\[
  \phi_m(x)= [f_0(x):\cdots:f_r(x)],
\]
where $f_0,\ldots,f_r$ are coefficients of $s_0,\ldots,s_r$ when we take the underlying basis to be local coordinates at $x$.\footnote{The displayed expression defines $\phi_m(x)$ precisely when the $f_i$ do not all vanish at $x$.} Note that $\phi_m(x)$ does not depend on this choice of basis of local coordinates (by Remark \ref{rem:COB}).

It is worth pointing out that while the map $\phi_m$ itself may depend on the initial basis $s_0,\ldots,s_r$, the dimension of $\overline{\phi_m(X)}$ does not, and this is all we need to define Kodaira dimension. In particular, the \emph{Kodaira dimension} of $X$ is
\[
  \kappa(X)=\max_{m>0}\dim\overline{\phi_m(X)},
\]
where we consider only those $m$ for which $\phi_m$ is defined (i.e., where $H^0 (X, \omega _X ^ {\otimes m })$ is nonzero), taking $\max\varnothing=-\infty$.

\begin{defn}\label{def:GT}
$X$ is \emph{of general type} if $\kappa(X)=\dim X$.
\end{defn}

Note that $X$ is of general type if and only if $\phi_m$ is generically finite onto its image for some $m>0$. In fact, if $X$ is of general type then for all sufficiently large $m$, $\phi_m$ is birational onto its image. A theorem of Hacon and McKernan \cite[Theorem 1.1]{HM} (independently due to Takayama \cite{Takayama}, Tsuji \cite{Tsuji}) gives a uniform version of this fact.

\begin{thm}[Hacon \& McKernan, Takayama, Tsuji]\label{thm:HM}
There is a positive integer $m(n)$ depending only on $n=\dim X$ such that $X$ is of general type if and only if $\phi_m$ is defined and birational onto its image for all $m\geq m(n)$. 
\end{thm}

We will end the subsection by remarking on some well-known facts which will be used in various parts of the paper, sometimes implicitly.

Let $f:X\dashrightarrow Y$ be a birational map of smooth projective varieties of dimension $n$. For each $m>0$, pullback induces an isomorphism
\[f^*:H^0(Y,\omega_Y^{\otimes m})\longrightarrow H^0(X,\omega_X^{\otimes m}).
\]
Let $s\in H^0(Y,\omega_Y^{\otimes m})$. Since $X$ is smooth and $Y$ is projective, the valuative criterion of properness implies that $f$ is defined at the generic point of every codimension one subvariety of $X$ (see~\cite[Lemma~3.2]{Milne}). Thus the rational $m$-canonical form $f^*s$ is regular at each such point.

Let $U\subseteq X$ be an open set with local coordinates $t_1,\ldots,t_n$. Write
\[f^*s=g(dt_1\wedge\cdots\wedge dt_n)^{\otimes m}
\]
for some $g\in k(X)$. By the above, $g$ is regular at the generic point of every codimension one subvariety of $U$. Since $X$ is smooth, any pole of $g$ in $U$ would occur along a codimension one subvariety of $U$ (see~\cite[Tag~031T]{Stacks}). Thus $g$ is regular on all of $U$. 

Since we can cover $X$ by such open sets, we have
\[f^*s\in H^0(X,\omega_X^{\otimes m}).
\]
Applying the same argument to the birational inverse $f^{-1}:Y\dashrightarrow X$ gives a map
\[(f^{-1})^*:H^0(X,\omega_X^{\otimes m})\longrightarrow H^0(Y,\omega_Y^{\otimes m})
\]
which is inverse to $f^*$. 

More generally, if $f:X\dashrightarrow Y$ is a generically finite dominant rational map of smooth projective varieties, the same argument shows that pullback gives a map
\[f^*:H^0(Y,\omega_Y^{\otimes m})\longrightarrow H^0(X,\omega_X^{\otimes m}).
\]
Since we are working in characteristic zero, the differential of $f$ has full rank at the generic point of $X$, so $f^*$ is injective. For more details see \cite[Proposition~2.5 and Corollary~2.6]{Bejleri}.

\begin{rem}\label{rem:GT}
In the sequel, we will consider the notion of general type in the context of arbitrary  (integral) varieties. To explain this, recall that by resolution of singularities, every variety $X$ over an algebraically closed field $k$ admits a \emph{smooth projective model}, i.e., a smooth projective variety $Y$ birational to $X$. We then say that $X$ is \emph{of general type} if $\kappa(Y)=\dim X$. This is well-defined by birational invariance. For complete details, see \cite{Kollar}. 
\end{rem}

\subsection{The construction of our field}\label{sec:KC}

\begin{defn} \label{admiss} 
Let $F$ be a field.
We say that an $F$-variety $X$ is \emph{admissible} if $X_{\overline{F}}$ is integral and there is no dominant rational map from $X_{\overline{F}}$ to a positive-dimensional variety of general type over $\overline{F}$ (recall Remark \ref{rem:GT}).\footnote{This latter condition is equivalent to saying that $X_{\overline{F}}$ has \emph{Lang dimension} $0$.} 
\end{defn}

We will carry out our construction inductively in $\mc U\models\mathrm{ACF}_0$. Let $K_0=\ol{\QQ}$. Having constructed $K_n$, let $\mc V_n$ be a set of representatives of the $K_n$-isomorphism classes of admissible varieties over $K_n$. For each $X\in\mc V_n$ and $i<\omega$, choose a point $a_{X,i}\in X(\mc U)$ so that for any finitely many distinct pairs
\[(X_1,i_1),\ldots,(X_r,i_r)\in\mc V_n\times\omega,
\]
the tuple
\[(a_{X_1,i_1},\ldots,a_{X_r,i_r})
\]
is generic over $K_n$ on $X_1\times\cdots\times X_r$.
Such a choice is possible since the varieties in $\mc V_n$ are geometrically integral. Put
\[K_{n+1}=K_n(a_{X,i}:X\in\mc V_n,\ i<\omega)
\]
and let
\[K=\bigcup_{n<\omega}K_n.
\]

Readers familiar with the construction of curve-excluding fields, $C\mathrm{XF}$, in~\cite{JY} will recognize the similar idea in our construction of $K$. In~\cite{JY}, points are added to varieties while preventing a fixed curve of genus at least two (which is of general type) from acquiring new points. Here we require that none of the positive-dimensional varieties of general type acquire a generic point over the field constructed so far.

Our main result is the following.

\begin{thm}\label{mainthm}
The field $K$ is a countable stable field of characteristic zero which is not algebraically closed.
\end{thm}

In Section \ref{strong}, we will show that $K$ is not algebraically closed. Sections \ref{axioms} and \ref{wrapup} will be devoted to showing that $\text{Th}(K)$ is stable.

\section{Geometric Lang}\label{sec:GL}

We will need the following fact.

\begin{fact}[Additivity of Kodaira dimension]
\label{additivity}
Let $f:X\to Y$ be a dominant morphism of smooth projective varieties with integral geometric generic fiber $Z$. Then
\[
\kappa(X)\leq \kappa(Z)+\dim Y.
\]
If $Y$ is of general type, then equality holds.
\end{fact}

The inequality is usually called easy addition. The equality when $Y$ is of general type is a theorem of Viehweg \cite[Satz III]{V}. We record the two consequences which we will use repeatedly.

 Given $k\prec\mathcal{U}$ and an $r$-tuple $b$ from $\mathcal{U}$,  the \emph{locus of $b$ over $k$}, denoted $\loc_k(b)$, is the smallest Zariski closed subset of $\mathbb{A}^r$ defined over $k$ and containing $b$.

\begin{cor}\label{addgentype}
Let $a,b$ be finite tuples from $\mathcal{U}$.
\begin{enumerate}[$(1)$]
\item If $\loc_k(a,b)$ is of general type, then
$\loc_{\acl(kb)}(a)$ is of general type.
\item If $\loc_{\acl(kb)}(a)$ and $\loc_k(b)$ are both of general type, then $\loc_k(a,b)$ is of general type.
\end{enumerate}
\end{cor}

\begin{proof}
Let $c$ be a tuple such that $k(b,c)$ is the relative algebraic closure of $k(b)$ in $k(a,b)$. Consider the projection \[ \loc_k(a,b,c)\longrightarrow \loc_k(b,c).
\]
The source is birational to $\loc_k(a,b)$, while the target is a generically finite cover of $\loc_k(b)$. The generic fiber is geometrically integral and its base change to $\acl(kb)$ is $\loc_{\acl(kb)}(a)$.

Passing to smooth projective models and resolving the map, (1) follows from the inequality in Fact~\ref{additivity} and (2) from the equality, since a generically finite cover of a variety of general type is of general type.
\end{proof}

Now let $L$ be an algebraically closed extension of $k$. The next lemma says that any extension (to $L$) of the generic type of a variety of general type over $k$ is the generic type of a variety of general type over $L$. This is obvious when taking a nonforking extension. Note also that points are of general type in our notation. 

\begin{lem} \label{specgentype}
Let $k\subseteq L$ be algebraically closed. Given a finite tuple $a$, if $\loc_k(a)$ is of general type, then $\loc_L(a)$ is of general type. 
\end{lem}

\begin{proof}
Take a maximal subset $t$ of $L$ algebraically independent over $k(a)$ and let $K=\acl(kt)$. Since $a$ is independent from $t$ over $k$, the type of $a$ over $K$ is a nonforking extension of its type over $k$. In particular, $\loc_K(a)$ is of general type.

By maximality of $t$, we have $L\subseteq\acl(Ka)$. Hence $L$ has finite transcendence degree over $K$. Taking a transcendence basis $d$ of $L$ over $K$, we have
\[d\in\acl(Ka) \qquad\text{and}\qquad L=\acl(Kd).
\]
Consider the projections
\[\loc_K(a)\ \longleftarrow\ \loc_K(d,a) \longrightarrow\ \loc_K(d).
\]
The map on the left is generically finite, so $\loc_K(d,a)$ is of general type. Applying Corollary~\ref{addgentype}(1) to the map on the right, we see that $\loc_{\acl(Kd)}(a)=\loc_L(a)$ is of general type.
\end{proof}

Given a type $p\in S_n(k)$, the \emph{locus} of $p$ is $\loc_k(a)$ where $a\models p$. Suppose this locus is of general type. Then 
Lemma \ref{specgentype} says that the same is true of any extension of $p$ to a larger model $L\supseteq k$. We ultimately want to show that this is actually witnessed by a formula in $p$ (in a sense made precise below). This is exactly what the geometric Lang conjecture gives us.

\begin{thm}[Geometric Lang]  \label{GLang}  Let $X$ be a smooth projective complex variety of general type. Then there is a nonempty Zariski open $U\subseteq X$ such that every integral closed subvariety of $X$ meeting $U$ is of
general type.   
\end{thm}

This formulation of \ref{GLang} is $(1)\Rightarrow(2)$ in \cite[Conjecture 3.4]{EJR} (taking $p=1$ there). OpenAI has recently announced a proof. In particular, the first assertion of \cite[Theorem~14.1, p.~82]{O}, specialized to $D=\emptyset$, gives a stronger statement.

\begin{rem}
Related specialization results have been studied in the literature on hyperbolicity. For instance, van Bommel, Javanpeykar and Kamenova~\cite[Theorem~1.7]{BJK} show that, given a projective morphism $X\to S$ of complex varieties, the set of $s\in S$ such that every subvariety of $X_s$ is of general type is a countable intersection of Zariski open sets. Constructibility in a special case for surfaces was established by Ascher and Javanpeykar~\cite[Lemma~6.3]{AJ}.
\end{rem}

From Theorem \ref{GLang}, we obtain the desired conclusion alluded to above.

\begin{cor}\label{defGLang}
If $p\in S_n(k)$ has locus of general type, then there is a formula $\varphi(x)\in p$ such that, for any algebraically closed extension $L\supseteq k$ and every $a\models\varphi(x)$,  $\loc_L(a)$ is of general type.
\end{cor}
\begin{proof}
Let $\mathcal G_n(k)\subseteq S_n(k)$ consist of the types whose loci are of general type. We first show that $\mathcal{G}_n(k)$ is open (in the usual topology on the type space).\footnote{In fact, Theorem \ref{GLang} is equivalent to the statement that $\mathcal{G}_n(k)$ is open for all $n$ and $k$.}
Suppose first that $k=\CC$ and let $p\in\mathcal G_n(\CC)$. Take $a\models p$ and put $X=\loc_{\CC}(a)$. Let $Y$ be a smooth projective model of $X$ and take nonempty Zariski open subsets $U\subseteq X$ and $V\subseteq Y$ together with an isomorphism
\[f:U\longrightarrow V
\]
defined over $\CC$. Shrinking $U$ and $V$ if necessary, we may assume that $V$ is contained in an affine chart of $Y$.

Since $Y$ is of general type, by Theorem~\ref{GLang} there is a nonempty Zariski open subset $W\subseteq Y$ such that every integral closed subvariety of $Y$ meeting $W$ is of general type. Let $\varphi(x)$ be a formula over $\CC$ defining
\[f^{-1}(V\cap W).
\]
Since this is a nonempty Zariski open subset of $X$ and $a$ is generic on $X$ over $\CC$, we have $\varphi(x)\in p$.

Now suppose $b\models\varphi(x)$. Since $f(b)\in W$, we have that $\loc_{\CC}(f(b))$ is of general type. But $b$ and $f(b)$ are interdefinable over $\CC$, so $\loc_{\CC}(b)$ and $\loc_{\CC}(f(b))$ are birational. Thus $\loc_{\CC}(b)$ is also of general type. It follows that
\[[\varphi(x)]\subseteq\mathcal G_n(\CC),
\]
as desired. Now suppose $k$ is countable. We may assume $k\subseteq\CC$. Consider the restriction map
\[r:S_n(\CC)\longrightarrow S_n(k).
\]
By Lemma~\ref{specgentype},
\[r(S_n(\CC)\setminus\mathcal G_n(\CC))\subseteq S_n(k)\setminus\mathcal G_n(k).
\]
The reverse inclusion follows by taking nonforking extensions. Thus $\mathcal G_n(k)$ is open by compactness. For arbitrary $k$ and $p\in\mathcal G_n(k)$, take a countable algebraically closed subfield $k_0$ of $k$ over which the locus of $p$ is defined. Then $p|_{k_0}\in\mathcal G_n(k_0)$ and, by Lemma~\ref{specgentype}, any formula witnessing openness at $p|_{k_0}$ also witnesses openness at $p$. Now fix $p\in\mathcal{G}_n(k)$ and choose $\varphi(x)\in p$ such that $[\varphi(x)]\subseteq \mathcal{G}_n(k)$. Then $\varphi(x)$ is as desired by Lemma \ref{specgentype}.
\end{proof}

\providecommand{\sa}{\preceq_{\mathrm a}}
\providecommand{\ld}[1]{\ind\nolimits^{\mathrm{ld}}_{#1}}

\section{Admissible extensions}\label{strong}
In this section we define admissible field extensions and develop their basic properties. We have two main applications in mind. First, we will show that the extensions occurring in the construction of $K$ are admissible (see Proposition \ref{strongstage}), from which we will deduce that $K$ is not algebraically closed (see Corollary \ref{squareclasses}). Second, we will show that admissible extensions form an elementary class (Proposition \ref{strongpairs}). We note that only the second application will require geometric Lang (Theorem \ref{GLang}). 

We continue to work in a large saturated model $\mc U \models \text{ACF}_0$.

\subsection{Admissible extensions and general type}

Recall that in Remark \ref{rem:GT}, we extended the definition of general type from projective varieties to arbitrary varieties over algebraically closed fields. Now we extend it further to arbitrary fields. 
Given a field $F$, we say that an integral $F$-variety $X$   is \emph{of general type} if some (equivalently, every) irreducible component of $X_{\overline{F}}$ is in the sense of Remark \ref{rem:GT}. Note  that for a tuple $a$, $\loc_F(a)$ is of general type if and only if $\loc_{\overline{F}}(a)$ is of general type.

\begin{defn}\label{def:AFE}
Given an extension $M\supseteq F$, we write $F \sa M$, and say that $M$ is an \emph{admissible extension} of $F$, if $\loc_F(a)$ is admissible for every finite tuple $a\in M$.
\end{defn}

Let $M\ld{F} L$ denote linear disjointness over $F$, that is, the injectivity of the natural map $M\otimes_F L\to ML$, 
where $ML$ denotes the composite of $M$ and $L$. We will tacitly use facts about linear disjointness that are routine applications of standard axioms such as symmetry, base monotonicity, and transitivity; see \cite[Lemmas 2.5.1 and 2.5.3]{FJ}. For example, using these one can see that if $M\ld{F} L$ and $F\subseteq E\subseteq M$, then $M\ld{E} EL$.

\begin{rem}\label{rem:strong-reg}
If $F\sa M$ then the following equivalent conditions hold:
\begin{enumerate}
\item $\loc_F(a)$ is geometrically integral for every finite tuple $a$ from $M$.
\item $M/F$ is \emph{regular}, that is, $F$ is relatively algebraically closed in $M$.
\item $M\ld{F} \overline{F}$.
\end{enumerate}
The equivalence of these conditions is standard (see \cite{FJ}). Assuming $F\sa M$, condition (1) holds since an $F$-variety $X$ is geometrically integral if and only if $X_{\overline{F}}$ is integral. 
\end{rem}

Our next goal is to prove a characterization of admissible extension interms of loci of generic type (see Lemma \ref{teststrong}). By definition, to check that an extension $M/F$ is admissible, we must work with loci of tuples in $M$, extending scalars to $\ol F$, and then consider dominant rational maps over $\ol F$ from such loci to arbitrary positive-dimensional varieties of general type. Lemma \ref{teststrong} will allow us to work entirely over $F$ and to consider only the loci themselves. 

To see the main issue,  suppose $M/F$ is regular and $X=\loc_F(a)$ is inadmissible for some tuple $a$ from $M$. By definition, there is a dominant rational map $f$ from $X_{\ol F}$ to a positive-dimensional variety $Y$ of general type. Without loss of generality, $Y$ is affine. 
Since $a$ remains generic over $\ol F$, the tuple $b=f(a)$ is generic on $Y$ over $\ol F$. So $b\in \ol F(a)=\dcl(\ol F a)$ and $\loc_{\ol F}(b)=Y$ is positive-dimensional and of general type.  The key step in the proof of Lemma \ref{teststrong} is to find a tuple $c\in F(a)=\dcl(Fa)$ whose locus over $F$ is positive-dimensional and of general type.  One should be able to do such an argument via a variety of methods (Weil restriction, playing with trace maps, etc.), but we give an elementary argument using the Vandermonde matrix.  First we need a  lemma.

\begin{lem}\label{jointgentype}
Suppose $F\subseteq L$ and $a_1,\ldots,a_r$ are finite tuples such that each $\loc_F(a_i)$ is of general type. Then $\loc_L(a_1,\ldots,a_r)$ is of general type.
\end{lem}

\begin{proof}
Replacing $F$ and $L$ by their algebraic closures, we may assume that both are algebraically closed.  We argue by
induction on $r$. The case $r=1$ is Lemma~\ref{specgentype}.

Suppose $r>1$ and let $b=(a_1,\ldots,a_{r-1})$. By induction,
$\loc_L(b)$ is of general type. Applying Lemma \ref{specgentype}
to $F\subseteq\acl(Lb)$, we see that $\loc_{\acl(Lb)}(a_r)$
is also of general type. Thus $\loc_L(b,a_r)$ is of general
type by Corollary \ref{addgentype}(2).
\end{proof}

We now prove the characterization of admissible extensions discussed above.

\begin{lem}\label{teststrong}
Let $M/F$ be a field extension. The following are equivalent.
\begin{enumerate}[$(1)$]
\item $F\sa M$.
\item For every finite tuple $a$ from $M$, if $\loc_F(a)$ is of general type then $a$ is a tuple from $F$.
\end{enumerate}
\end{lem}

\begin{proof}
Suppose $F\sa M$ and fix $a\in M$ with $\loc_F(a)$ of general type. Since $\loc_F(a)$ is admissible, it must then be zero-dimensional, i.e., $a$ is algebraic over $F$. So $a\in F$ since $M/F$ is regular by Remark \ref{rem:strong-reg}.

Conversely, assume (2). As in the above argument, this implies that  $M/F$ is regular (via Remark \ref{rem:strong-reg}). Now fix a tuple $a$ from $M$ and suppose, for a contradiction, that $X=\loc_F(a)$ is inadmissible. Since $M/F$ is regular, $X$ is geometrically integral and $a$ is still generic in $X_{\ol F}$ over $\ol F$. Thus, by inadmissibility, there is a tuple $b\in\dcl(\overline{F}a)$ such that $\loc_{\ol F}(b)$ is positive-dimensional and of general type. Since $\dcl(\ol F a)=\ol F(a)$, there is a finite Galois extension $E=F(e)$ such that $b\in E(a)$.

Let $d=[E:F]$. Since $M/F$ is regular, $F(a)$ and $E$ are linearly disjoint over $F$. In particular, $e$ still has degree $d$ over $F(a)$, so we can write
\[
b=c_0+c_1e+\cdots+c_{d-1}e^{d-1},
\]
where each $c_j$ is a tuple from $F(a)$. Let $e_1,\ldots,e_d$ be the conjugates of $e$ over $F$, and let $b_1,\ldots,b_d$ be the corresponding conjugates of $b$ over $F(a)$. Since $\loc_F(b_i)=\loc_F(b)$ for each $i$, and $\loc_F(b)$ is of general type, it follows from Lemma \ref{jointgentype} that $\loc_E(b_1,\ldots,b_d)$ is of general type. Moreover, this locus is positive-dimensional since $b$ is not algebraic over $E$.

Now 
\[
\begin{pmatrix}
b_1\\
b_2\\
\vdots\\
b_d
\end{pmatrix}
=
\begin{pmatrix}
1&e_1&\cdots&e_1^{d-1}\\
1&e_2&\cdots&e_2^{d-1}\\
\vdots&\vdots&&\vdots\\
1&e_d&\cdots&e_d^{d-1}
\end{pmatrix}
\begin{pmatrix}
c_0\\
c_1\\
\vdots\\
c_{d-1}
\end{pmatrix}.
\]
Since the Vandermonde matrix $(\sigma(e)^j)_{\sigma\in\operatorname{Gal}(E/F),\,0\leq j<d}$ is invertible over $E$, we have
\[
\dcl(Ec)=\dcl(E,\sigma(b):\sigma\in\operatorname{Gal}(E/F)),
\]
where $c=(c_0,\ldots,c_{d-1})$. Thus the corresponding loci are birational over $E$, so $\loc_E(c)$ is positive-dimensional and of general type.
Since $E/F$ is algebraic, $\loc_F(c)$ is also
positive-dimensional and of general type.
Since $c\in F(a)\subseteq M$, condition (2) implies that $c\in F$, a contradiction.
\end{proof}

\subsection{Admissibility in families}
We will need to know that admissibility is preserved under extension of scalars. We will in fact need a uniform version of this observation. To determine whether a variety is admissible, it might seem that we must consider rational maps of arbitrarily high degree to arbitrary varieties of general type, but this is precisely where the result of Hacon and McKernan  will intervene (recall Theorem \ref{thm:HM}).

\begin{lem}\label{admissiblefamilies}
Let $S$ be a variety over a field $F$  and let $\pi\colon\mathcal X\to S$ be a separated morphism of finite type over $F$. Given $K\supseteq F$ and $s\in S(K)$, let $X_s$ denote
the fiber of $\pi$ over $s$.

There are constructible subsets $A,G\subseteq S$ defined over $F$ such that for every $K/F$ and $s\in S(K)$,
\[
\begin{aligned}
 s\in A(K)&\quad\Leftrightarrow\quad X_s\text{ is admissible},\\
 s\in G(K)&\quad\Leftrightarrow\quad X_s\text{ is geometrically integral and of general type}.
\end{aligned}
\]
On each affine chart of $S$ these conditions are given by quantifier-free formulas in the language of rings with parameters from $F$, uniformly in $K$.
\end{lem}

\begin{proof}
We work in $\mathrm{ACF}_0$ over an arbitrary algebraically closed field $k\supseteq F$. Geometric integrality is constructible~\cite[Tags~0579 and 055B]{Stacks}, so we may restrict our attention to the geometrically integral fibers. Since both admissibility and being of general type are birational invariants, after partitioning the base into finitely many locally closed sets over $F$, we may assume that $\pi$ is smooth and projective of relative dimension $n$. We continue to write $S$ for the piece under consideration. Points are both admissible and of general type, so suppose $n>0$.

For each $1\leq p\leq n$, let $m(p)$ be as in the theorem of Hacon and McKernan~\cite[Theorem~1.1]{HM}. For $s\in S(k)$, we will consider the spaces
\[
H^0\left(X_s,\left(\bigwedge\nolimits^p\Omega^1_{X_s/k}\right)^{\otimes m(p)}\right).
\]
Note that when $p=n$ this is precisely the space of regular $m(n)$-canonical forms on $X_s$.

We need to choose bases of these spaces uniformly as the parameter $s$ varies. By semicontinuity, after partitioning the base into finitely many locally closed sets, we may assume that for each $1\leq p\leq n$ the dimension of the corresponding space is constant. By Grauert's theorem (see~\cite[III, Theorem~12.8 and Corollary~12.9]{Hartshorne}), for each $1\leq p\leq n$ there is a vector bundle on $S$ whose fiber over $s$ is
\[H^0\left(X_s,\left(\bigwedge\nolimits^p\Omega^1_{X_s/k}\right)^{\otimes m(p)}\right).\]
After further partitioning $S$, we may assume that each of these vector bundles is trivial. Thus we can choose bases of the above spaces varying algebraically with $s$ over $F$. 

We first focus on the constructible set $G$.
If $H^0(X_s,\omega_{X_s}^{\otimes m(n)})$ is zero, then $G$ is empty on this piece by Theorem~\ref{thm:HM}. Otherwise, let $\Phi_s$ be the $m(n)$-canonical map of $X_s$ given by the basis chosen above. Then let 
\[ G(k)=\{s\in S(k):\dim\Phi_s(X_s)=n\}.\]
Note that if $X_s$ is of general type then $\Phi_s$ is birational onto its image by Theorem~\ref{thm:HM}. Conversely, if $\dim\Phi_s(X_s)=n$, then $X_s$ is of general type (by the definition of Kodaira dimension). Constructibility of $G$ over $F$ follows from definability of dimension in $\mathrm{ACF}_0$.

Now we focus on $A$.
Recall that $X_s$ is inadmissible if and only if there is a dominant rational map over $k$ from $X_s$ to a positive-dimensional variety of general type. Let $U_1,\ldots,U_\ell$ be a finite Zariski open cover of $\mathcal X$ trivializing $\Omega^1_{\mathcal X/S}$. Since $\pi$ is smooth, each $\pi(U_i)$ is open in $S$. After further partitioning $S$, we may assume that one of the $U_i$, say $U$, meets every fiber of $\pi$. In the induced trivializations, each of the basis sections chosen above is given on $U$ by a tuple of regular functions. Let $h_1,\ldots,h_N$ be the collection of all these regular functions together with the constant function $1$.

We claim that $X_s$ is inadmissible if and only if there is a rational map from $X_s$ to $\mathbb P^{N-1}$ given in homogeneous coordinates by $k$-linear combinations of the $h_i|_{U_s}$ such that the Zariski closure of its image is positive-dimensional and of general type.

Let $h=(h_1,\ldots,h_N)^{\mathsf t}$. For $s\in S(k)$ and $M\in\operatorname{Mat}_N(k)$ such that $Mh$ is not identically zero on $U_s$, let
\[ \psi_{s,M}:X_s\dashrightarrow\mathbb P^{N-1} \]
be the rational map given by $x\mapsto [Mh(x)]$ and let $Z_{s,M}$ be the Zariski closure of its image. Let
\[ B=\{(s,M):\dim Z_{s,M}>0\text{ and }Z_{s,M}\text{ is of general type}\}. \]
Our claim is that
\[ A(k)=S(k)\setminus\operatorname{pr}_S(B).
\]

If $(s,M)\in B$, then $\psi_{s,M}$ gives a dominant rational map from $X_s$ to $Z_{s,M}$, so $X_s$ is inadmissible. Conversely, suppose $X_s$ is inadmissible. Then there is a dominant rational map $f:X_s\dashrightarrow Y$ over $k$ where $Y$ is a positive-dimensional variety of general type. Passing to a smooth projective model, we may assume that $Y$ is smooth and projective. Let $a$ be generic on $X_s$ over $k$, $p=\dim Y$ and $m=m(p)$. Pulling back a basis $t_0,\ldots,t_r$ of the regular $m$-canonical forms on $Y$ gives linearly independent elements
\[ u_i=f^*t_i\in H^0\left(X_s,\left(\bigwedge\nolimits^p\Omega^1_{X_s/k}\right)^{\otimes m}\right).\]
Since $f$ is dominant and we are working in characteristic zero, the differential of $f$ has rank $p$ at $a$, giving linear independence of the $u_i$. To see regularity, since $X_s$ is smooth and $Y$ is projective, $f$ is defined at the generic point of every codimension one subvariety of $X_s$ (see~\cite[Lemma~3.2]{Milne}). Thus each $u_i$ is regular at every such point. On any affine open subset of $X_s$ trivializing $\left(\bigwedge\nolimits^p\Omega^1_{X_s/k}\right)^{\otimes m}$, the coordinates of $u_i$ are therefore rational functions which are regular in codimension one. Since $X_s$ is smooth, these functions are regular everywhere on this open subset.

When $p<n$ the bundle in this display need not be a line bundle. However, since the $t_i$ are sections of a line bundle on $Y$, we have
\[u_i=\left(\frac{t_i}{t_0}\circ f\right)u_0
\]
as rational sections. Since $a\in U_s$ and $u_0(a)\ne 0$, we may choose a coordinate projection $\lambda$ in our trivialization over $U_s$ such that $\lambda(u_0)(a)\ne 0$. Thus\[ \frac{\lambda(u_i)}{\lambda(u_0)}=\frac{t_i}{t_0}\circ f.\]

Since each $u_i$ is a $k$-linear combination of the basis sections chosen above, each $\lambda(u_i)$ is a $k$-linear combination of the $h_j|_{U_s}$. Moreover, the $\lambda(u_i)$ are linearly independent over $k$ since any linear relation among them gives the same linear relation among the $u_i$. Thus $r+1\leq N$ and we may choose $M\in\operatorname{Mat}_N(k)$ such that on $U_s$,
\[Mh=(\lambda(u_0),\ldots,\lambda(u_r),0,\ldots,0)^{\mathsf t}.\]
Let $b=\psi_{s,M}(a)$. Identifying $\mathbb P^r$ with the corresponding linear subspace of $\mathbb P^{N-1}$, we have the following diagrams.
\[\begin{tikzcd}[column sep=2.2em,row sep=2.4em]
 X_s \arrow[rr,dashed,"f"] \arrow[dr,dashed,"\psi_{s,M}"'] &&
 Y \arrow[dl,dashed,"\phi_m"] \\
 & Z_{s,M} &
\end{tikzcd}
\quad\quad
\begin{tikzcd}[column sep=2.2em,row sep=2.4em]
 a \arrow[rr,mapsto] \arrow[dr,mapsto] &&
 f(a) \arrow[dl,mapsto] \\
 & b &
\end{tikzcd}
\]
By our choice of $m$, $\phi_m$ is birational onto its image. Thus $\dcl(kb)=\dcl(kf(a))$ and $Z_{s,M}$ is birational to $Y$.

It remains to show that $B$ is definable over $F$. Let $T$ be the definable set of pairs $(s,M)$ for which $\psi_{s,M}$ is defined. Clearly the images of the maps $\psi_{s,M}$ form a definable family over $F$. By Johnson's result in the appendix to~\cite[Theorem~A.7(1)]{FLS}, their Zariski closures $Z_{s,M}$ also form a definable family over $F$.

For each positive integer $d$, consider the family of projective schemes $V_c$ given by at most $d$ homogeneous polynomials of degree at most $d$, where $c$ is the tuple of coefficients. By constructibility of geometric integrality, the condition that $V_c$ is geometrically integral and $V_c(k)=Z_{s,M}(k)$ is definable over $F$. For each $(s,M)\in T$, taking generators of the homogeneous ideal of $Z_{s,M}$, we obtain such a $c$ for some $d$. By compactness, some $d$ works uniformly for all $(s,M)\in T$.

Fix such a $d$. By the first part of the proof, the condition that $V_c$ is geometrically integral and of general type is definable over $F$. Thus $(s,M)\in B$ if and only if there is some $c$ such that $V_c(k)=Z_{s,M}(k)$ and $V_c$ is geometrically integral, positive-dimensional and of general type. Hence $B$, and consequently $A$, is definable over $F$.

Finally, given $K\supseteq F$ and $s\in S(K)$, we take $k=\overline K$. By quantifier elimination in $\mathrm{ACF}_0$ we obtain quantifier-free formulas over $F$, which we can evaluate in $K$ itself.
\end{proof}

We can now establish some basic properties of admissible extensions.

\begin{cor}\label{strongproperties}$~$
\begin{enumerate}[$(1)$]
\item If $E\sa F$ and $F\sa M$, then $E\sa M$.
\item If $F\sa M$ and $A$ is a subfield of $M$, then $A\cap F\sa A$.
\item If $(M_i)_{i\in I}$ is a directed family of fields and $F\sa M_i$ for each $i\in I$, then
$F\sa\bigcup_{i\in I}M_i$.
\item If $M\ld F L$ then $F\sa M$ if and only if $L\sa ML$.
\end{enumerate}
\end{cor}

\begin{proof}
Suppose $F\sa M$ and $E\subseteq F$. If $a$ is a tuple from $M$ such that $\loc_E(a)$ is of general type, then $\loc_F(a)$ is of general type by Lemma \ref{jointgentype}. Thus $a\in F$ by Lemma \ref{teststrong}.

If $E\sa F$, another application of Lemma~\ref{teststrong} gives $a\in E$, proving (1). Taking $E=A\cap F$ and $a$ from $A$ gives (2). Part (3) is immediate from the definition of admissible extensions.

For (4), suppose $M\ld F L$. Then for any tuple $a$ from $M$, linear disjointness gives
\[
    \loc_L(a)=\loc_F(a)_L.
\]
By Lemma~\ref{admissiblefamilies}, $\loc_L(a)$ is admissible if and only if $\loc_F(a)$ is admissible. Thus, if $L\sa ML$, then $F\sa M$, proving the reverse implication of (4). 

For the forward implication, suppose $F\sa M$. By Lemma~\ref{teststrong}, it suffices to show that if $b$ is a tuple from $ML$ such that $\loc_L(b)$ is of general type, then $b\in L$.
Choose a tuple $a$ from $M$ such that
\[
    b\in L(a)=\dcl(La).
\]
By the above, $\loc_L(a)$ is admissible. Since $b\in\dcl(\ol L a)$ and $\loc_{\ol L}(b)$ is of general type, we must have $b\in\acl(L)$. But $\loc_L(a)$ is geometrically integral, so $L(a)/L$ is regular. Thus
\[
    b\in L(a)\cap\acl(L)=L.\qedhere
\]
\end{proof}

\subsection{Admissible extensions in  $K$}
We now return to the field $K$ constructed in Section \ref{sec:KC}. Recall that $K_0=\ol{\QQ}$ and that $K_{n+1}$ is obtained from $K_n$ by adjoining countably many independent generic points of each admissible variety over $K_n$. Note in particular that $K$ is countable, since there are only countably many varieties up to isomorphism over a countable field.

\begin{prop}\label{strongstage}
Let $v$ be any one of the generic points adjoined at stage $n+1$. Then
\[K_n\sa K_n(v)\sa K.
\]
In particular, $\ol{\QQ}\sa K$.
\end{prop}

\begin{proof}
For any tuple $a$ from $K_n(v)$, $\loc_{K_n}(a)$ is rationally dominated by $\loc_{K_n}(v)$, so is admissible. Thus $K_n\sa K_n(v)$.

To see that $K_n(v)\sa K_{n+1}$, enumerate the points adjoined at stage $n+1$ as $v=v_0,v_1,\ldots$ and let
\[E_i=K_n(v_0,\ldots,v_i).
\]
By our choice of the generic points, $v_{i+1}$ remains generic on its variety over $E_i$. Thus
\[K_n(v_{i+1})\ld{K_n}E_i.
\]
Since $K_n\sa K_n(v_{i+1})$ by the preceding paragraph, Corollary~\ref{strongproperties} gives
\[E_i\sa E_i(v_{i+1})=E_{i+1}.
\]
By transitivity and taking unions, we have
\[K_n(v)=E_0\sa\bigcup_{i<\omega}E_i=K_{n+1}.
\]
It follows that $K_n\sa K_{n+1}$ for every $n$. Another application of transitivity and taking unions gives $K_n(v)\sa K$.
\end{proof}

We can now deduce that $K$ is not algebraically closed using a square-class argument similar to \cite[Claim 4.26]{JY}.

\begin{cor}\label{squareclasses}
The group $K^\times/(K^\times)^2$ is infinite. Thus $K$ is not algebraically closed.
\end{cor}

\begin{proof}
Let $t$ be one of the generic points of the affine line adjoined at the first stage of the construction. By Proposition~\ref{strongstage}, $\ol{\QQ}(t)\sa K$, so $\ol{\QQ}(t)$ is relatively algebraically closed in $K$. We claim that the elements $t-c$ for $c\in \ol{\QQ}$ are in distinct square classes in $K$. Indeed, for $c\ne d$, the rational function
\[\frac{t-c}{t-d}
\]
has a simple zero at $c$, so is not a square in $\ol{\QQ}(t)$. By relative algebraic closedness, these rational functions are  also not squares in $K$.
\end{proof}

\begin{rem}\label{rem:notbounded}
The previous corollary shows that $K$ has infinitely many quadratic extensions, and hence is not bounded. This will also follow from the stability of $\text{Th}(K$) (Theorem~\ref{mainthm}) and the fact that bounded infinite stable fields are separably closed by Poizat~\cite{Poizat}. In the same vein, since large stable fields are separably closed~\cite{JTWY}, it will follow that $K$ is not large. However, we will be able to observe this explicitly well before finishing the proof of stability (see Remark \ref{rem:notlarge}). 
\end{rem}

\section{The theory of $K$}\label{axioms}
 Let $K$ be the field constructed in Section \ref{sec:KC} and 
let $T=\operatorname{Th}(K)$ in the language of rings. In this section, we give explicit  axioms satisfied by $K$. We work backward from pairs: we first axiomatize admissible field extensions, then show that $\ol{\QQ}$ is definable in $K$ and we isolate a specific \emph{density axiom} (D) of $T$. Finally, we show $T$ is the model companion of its universal part in a suitable expansion of the language of rings.

\subsection{Axiomatizing admissible pairs}

 We call $(M,F)$ an \emph{admissible pair} if $F\sa M$. We will work with such pairs in the language of rings with a unary predicate $P$ for the distinguished subfield $F$.

We will need the next lemma, which sharpens the characterization of admissible extensions given by Lemma \ref{teststrong} in the case that the base field is algebraically closed. In particular, in this case it suffices to consider loci over the fixed field $\ol{\QQ}$. 

\begin{lem}\label{strongoverconstants}
Let $M/F$ be a field extension with $F$ algebraically closed. The following are equivalent.
\begin{enumerate}[$(1)$]
\item $F\sa M$.
\item For every finite tuple $a$ from $M$, if $\loc_{\ol{\QQ}}(a)$ is of general type then $a$ is a tuple from $F$.
\end{enumerate}
\end{lem}

\begin{proof}
For $(1)\Rightarrow (2)$, if 
$F\sa M$ and $\loc_{\ol{\QQ}}(a)$ is of general type, then  $\loc_F(a)$ is of general type by Lemma~\ref{specgentype}, so $a\in F$ by Lemma~\ref{teststrong}.

We prove the contrapositive of $(2)\Rightarrow (1)$. Suppose $F\not\sa M$. By Lemma \ref{teststrong}, there is a tuple $a$ from $M$ outside $F$ such that $X=\loc_F(a)$ is of general type. Let $s$ be a tuple from $F$ coding $X$ and take a transcendence basis $t=(t_1,\ldots,t_r)$ of $\ol{\QQ}(s)$ over $\ol{\QQ}$. Choose $v_i\in F$ such that $v_i^2=t_i^5-1$ and set $s'=(t,v)$. For each $i$, $\loc_{\ol{\QQ}}(t_i,v_i)$ is the genus two curve $y^2=x^5-1$, and hence is of general type. Therefore $\loc_{\ol{\QQ}}(s')$ is of general type by Lemma \ref{jointgentype}.  Since $s\in\acl(\ol{\QQ}s')$, $X$ is defined over $\acl(\ol{\QQ}s')$. Thus $\loc_{\acl(\ol{\QQ}s')}(a)$ is also of general type. By Corollary~\ref{addgentype}(2), $\loc_{\ol{\QQ}}(s',a)$ 
is of general type. Since $(s',a)$ is a tuple from $M$ which is not in $F$, we have established the failure of (2).
\end{proof}

\begin{prop}\label{strongpairs}
Admissible pairs form an elementary class.
\end{prop}

\begin{proof}
We first axiomatize the admissible pairs $(M,F)$ with $F$ algebraically closed. As in the proof of Corollary \ref{defGLang}, we let  $\mc G_n(\ol{\QQ})$ consist of the types whose loci are of general type. For each $n\geq 1$, let $\Phi_n$ be the set of quantifier-free formulas $\varphi(x)$ over $\emptyset$ in the language of rings, with $|x|=n$, such that any type in $S_n(\ol{\QQ})$ containing $\varphi(x)$ is in $\mc G_n(\ol{\QQ})$. We claim that every type in $\mc G_n(\ol{\QQ})$ contains some $\varphi(x)$ in $\Phi_n$. Indeed, fix $p\in\mc G_n(\ol{\QQ})$. By Corollary \ref{defGLang}, there is a formula $\psi(x)\in p$ such that any type in $S_n(\ol{\QQ})$ containing $\psi(x)$ is in $\mc G_n(\ol{\QQ})$. Since any automorphism of $\mc U$ fixes $\ol{\QQ}$ setwise, it follows that $\mc G_n(\ol{\QQ})$ is $\emptyset$-invariant. Let $\varphi(x)$  be a parameter-free formula equivalent to the disjunction of the finitely many conjugates of $\psi(x)$. Then any type in $S_n(\ol{\QQ})$ containing $\varphi(x)$ is in $\mc G_n(\ol{\QQ})$. We may also assume that $\varphi(x)$ is quantifier-free (by quantifier elimination in ACF$_0$). So $\varphi(x)\in \Phi_n$ and $p$ contains $\varphi(x)$, as desired.

Now consider the sentence 
\[\forall x\left(\varphi(x)\longrightarrow\bigwedge_{i=1}^n P(x_i)\right)
\]
where $\varphi(x)$ is from  $\Phi_n$ for some $n$. Since $\varphi$ is quantifier-free, its interpretation in a subfield $M$ agrees with its interpretation in $\mc U$ on tuples from $M$. Let $\Sigma$ consist of axioms for pairs of fields $(M,F)$ with $F$ algebraically closed of characteristic $0$, together with all sentences of the above form as $\varphi(x)$ ranges over $\Phi_n$ for all $n$. By construction, $\Sigma$ axiomatizes the pairs $(M,F)$, with $F$ algebraically closed, such that every tuple $a$ from $M$ for which $\loc_{\ol{\QQ}}(a)$ is of general type belongs to $F$.  By Lemma~\ref{strongoverconstants}, this is precisely the class of admissible pairs $(M,F)$ with $F$ algebraically closed.

Finally, suppose that $F$ is arbitrary and $F\sa M$. By regularity, $M\ld F\ol F$, so by Corollary~\ref{strongproperties}(4),
\[\ol F\sa M\ol F.
\]
Moreover, $M\cap\ol F=F$, so $(M,F)$ is a substructure of $(M\ol F,\ol F)$. Conversely, every subpair of an admissible pair is admissible by Corollary~\ref{strongproperties}(2).
Thus, relative to the class of pairs of fields, the admissible pairs are precisely the models of  $\Sigma_\forall$. 
\end{proof}
\begin{rem}
  In fact, Proposition~\ref{strongpairs} is equivalent to geometric Lang. Given an algebraically closed field $k$ and a tuple $a$, $\loc_k(a)$ is not of general type if and only if there is an admissible pair $(M,F)$ with $k\subseteq F$ and $a\in M^n\setminus F^n$. The reverse direction follows from Lemmas~\ref{jointgentype} and~\ref{teststrong}. For the forward implication, suppose $\loc_k(a)$ is not of general type. Take $M=k(a)$ and choose a tuple $b$ from $M$ such that $\loc_k(b)$ is of general type and $\trdeg_k k(b)$ is maximal. Let  $F=M\cap\acl(kb)$. If $z$ is a tuple from $M$ such that $\loc_F(z)$ is of general type, then $\loc_k(b,z)$ is of general type by Corollary~\ref{addgentype}(2). By maximality of $b$, we have $z\in F$. Thus $F\sa M$ by Lemma~\ref{teststrong}. Moreover, $F\neq M$, since otherwise $\loc_k(a)$ would be a generically finite cover of $\loc_k(b)$ and hence of general type.
  
  Now suppose admissible pairs form an elementary class. By the claim and compactness, the set of types in $S_n(k)$ whose loci are not of general type is closed. Thus $\mathcal G_n(k)$ is open for every $n$ and $k$, which is equivalent to geometric Lang.  
\end{rem}

\subsection{The constants and the density axiom}
Recall that the construction of $K$ started with a fixed algebraically closed field $\ol{\QQ}$, but the language of rings does not have a predicate to recover it. We first show that $\ol{\QQ}$ is definable in $K$ in the language of rings.

\begin{lem}\label{defconstants}
Let $Y$ be the affine curve given by $y^2=x^5-1$. If $F\sa M$, then $Y(M)=Y(F)$. In particular, $\ol{\QQ}$ is existentially definable without parameters in $K$ by
\begin{equation}\label{constants}
\ol{\QQ}=\{u\in K:\exists v\ (v^2=u^5-1)\}.
\end{equation}
\end{lem}

\begin{proof}
Suppose $F\sa M$ and $(u,v)\in Y(M)$. Then $\loc_F(u,v)$ is either zero-dimensional or equal to $Y$. In either case it is of general type, so $(u,v)\in Y(F)$ by Lemma~\ref{teststrong}.

By Proposition~\ref{strongstage}, $\ol{\QQ}\sa K$, so $Y(K)=Y(\ol{\QQ})$. Since $\ol{\QQ}$ is algebraically closed, the projection of $Y(\ol{\QQ})$ onto the first coordinate is all of $\ol{\QQ}$, giving~\eqref{constants}.
\end{proof}

\begin{defn}
Let $C$ be the unary predicate defined without parameters by \[ C(x) \Leftrightarrow \exists y\ (y^2=x^5-1). \]
\end{defn}

By Lemma~\ref{defconstants}, $C(K)=\ol{\QQ}$. Since $C$ is $\emptyset$-definable, for every $M\models T$ we have
\[ (M,C(M))\equiv(K,\ol{\QQ}). \]
In particular, $C(M)$ is an algebraically closed subfield of $M$, which we call the \emph{field of constants} of $M$.

Note that the particular choice of the curve in Lemma \ref{defconstants} is not important, as long as it has genus at least two. We have chosen the curve in (\ref{constants}) for the sake of concreteness. 

\begin{rem}\label{rem:notlarge}
Recall that in Remark \ref{rem:notbounded} we observed that $K$ has infinitely many quadratic extensions, hence is not bounded. Using the previous result, we can now give an explicit argument that it is also not large. Indeed, take a nonsquare $t\in K$ and consider the smooth affine curve $X\colon y^2=t^5x^{10}-1$. For any $(x,y)\in X(K)$, we have $y^2=(tx^2)^5-1$. Thus $tx^2\in C(K)$ by~\eqref{constants}. Since $C(K)$ is algebraically closed and $t$ is not a square in $K$, we must have $x=0$. Hence, $X(K)=\{(0,i),(0,-i)\}$, so $K$ is not large. Actually, the field is Mordellic in the very strong sense: Any genus $2$ curve $X$ defined over $K$ has the property that if $|X(K)|$ is infinite, then $X$ is over $\ol{\QQ}$. Indeed, every finite tuple from $K$ is contained in some $F\sa K$ finitely generated over $\ol{\QQ}$ by our construction.  Take any such $F$ over which $X$ is defined; $X$ is of general type; we have $X(K)=X(F)$. Now the assertion follows from the function field Mordell theorem.
\end{rem}

\begin{prop}[cf.~{\cite[Proposition~2.5]{JY}}]\label{densityaxiom}
Let $M\models T$. Then for every admissible variety $X$ over $M$,
\begin{equation}\tag{D}\label{density}
X(M)\text{ is Zariski dense in }X.
\end{equation}
\end{prop}

\begin{proof}
Every nonempty affine open subset of an admissible variety is admissible. Thus~\eqref{density} is equivalent to every admissible affine variety over $M$ having an $M$-rational point.

Let $X$ be an admissible affine variety over $K$. Then $X$ is defined over some $K_n$ and is admissible over $K_n$ by Lemma~\ref{admissiblefamilies}. By construction, $X$ has a $K_{n+1}$-rational point.

Fix the number of variables, the number of defining equations and a bound on their degrees. Taking the coefficients as variables gives a family $X_b$ over $\QQ$. By Lemma~\ref{admissiblefamilies}, admissibility of $X_b$ is given by a quantifier-free formula $\theta(b)$ without parameters, after clearing denominators. Thus the sentence
\[\forall b\left(\theta(b)\longrightarrow\exists x\ (x\in X_b)\right)
\]
holds in $K$, and hence in $M$. Varying the bounds gives~\eqref{density}.
\end{proof}

\begin{cor}\label{strongexistential}
Let $M$ be a field of characteristic zero. The following are equivalent.
\begin{enumerate}
\item For every admissible variety $X$ over $M$, $X(M)$ is Zariski dense in $X$.
\item For every field extension $N$ of $M$, if $M\sa N$, then $M\preceq_\exists N$, that is, $M$ is existentially closed in $N$.
\end{enumerate}
\end{cor}

\begin{proof}
$(1)\Rightarrow(2)$ Suppose $M\sa N$, $\varphi(x)$ is a quantifier-free formula over $M$ and $N\models\varphi(a)$. Then $X=\loc_M(a)$ is admissible. Since $a$ is generic on $X$ over $M$, $\varphi(x)$ holds on a nonempty open subset of $X$ defined over $M$. By (1), this open contains an $M$-rational point.

$(2)\Rightarrow(1)$ Let $X$ be admissible over $M$. Then $M\sa M(X)$, so $M\preceq_\exists M(X)$ by (2). Every nonempty affine open subset of $X$ defined over $M$ contains the generic point of $X$, hence has an $M(X)$-rational point and therefore an $M$-rational point.
\end{proof}

\subsection{A criterion for admissibility}\label{composita}

\begin{lem}\label{pointedmoduli}
Let $\mc X\to S$ be a smooth projective family over $\CC$ with $S$ smooth and irreducible and all fibers geometrically integral, positive-dimensional and of general type.
For all sufficiently large $m$, if $x$ is generic on $S$ over $\CC$ and $p=(p_1,\ldots,p_m)$ consists of independent generics of $\mc X_x$ over $\CC(x)$, there is a tuple $q\in\dcl(\CC xp)$ such that
\[
\loc_{\CC}(q)\text{ is of general type}\qquad\text{and}\qquad p\in\dcl(\CC xqp_1).
\]
\end{lem}

\begin{proof}
By Abramovich~\cite[Theorems~0.1 and~3.1]{Abr}, for all sufficiently large $m$ the pointed birational moduli map
\[\mc X^m_S\dashrightarrow W_m
\]
is dominant and $W_m$ is of general type. On a nonempty open subset of the fibered power, two tuples in the same fiber with the same image are carried to one another by a single birational automorphism of the fiber.

Let $q$ be the image of $(x,p)$. Then $q$ is generic on $W_m$ over $\CC$. If $\sigma\in\operatorname{Aut}(\mc U/\CC xqp_1)$, the tuples $p$ and $\sigma(p)$ have the same image. Thus there is a birational automorphism $g$ of $\mc X_x$ with $g(p_i)=\sigma(p_i)$ for all $i$.

Indeed, we can apply the assertion over $\CC$ since $\acl(\CC xp\sigma(p))$ and $\CC$ are isomorphic over a countable field of definition of the family, the map and the open set, having the same transcendence degree over this field.

By~\cite[Theorem~1.1]{HMX}, the group of birational automorphisms of $\mc X_x$ is finite. Thus the code of the graph of $g$ has finite orbit over $\CC x$, so $g$ is defined over $\acl(\CC x)$. Since $g$ fixes $p_1$, a generic point over $\acl(\CC x)$, $g$ is the identity. Thus $\sigma$ fixes $p$.
\end{proof}

\begin{lem}\label{recovery}
Let $(b,z)$ be generic over $H$ on a positive-dimensional geometrically integral variety $V$. Suppose $\loc_{H(b)}(z)$ is of general type, possibly of dimension zero.
For all sufficiently large $m$, if $A\sa D$, $H\subseteq D$ and $(b_i,z_i)_{i=1}^m$ are independent generics of $V$ over $H$ in $D$ with each $b_i$ in $A$, then
\[z_m\in AH(z_1).
\]
\end{lem}

\begin{proof}
Choose a transcendence basis $t=(t_1,\ldots,t_r)$ of $H(b)/H$ among the coordinates of $b$. Let $E$ be the relative algebraic closure of $\ol H(t)$ in $\ol H(V)$ and let $e=[E:\ol H(t)]$. Choose a prime $\ell>\max\{3,e\}$ and adjoin $w=(w_1,\ldots,w_r)$ satisfying
\[w_j^\ell=1-t_j^\ell\qquad (1\leq j\leq r).
\]
The extension $\ol H(t,w)/\ol H(t)$ has degree $\ell^r$, being given by a product of Fermat curves. Thus $\ol H(t,w)$ is linearly disjoint from $E$ over $\ol H(t)$ by coprimality, and hence from $\ol H(V)$ by regularity of $\ol H(V)/E$. It follows that $V'=\loc_H(b,z,w)$ is geometrically integral.

The Fermat curves have genus $(\ell-1)(\ell-2)/2$, so $\loc_{\ol H}(t,w)$ is of general type. Since $\acl(Htw)=\acl(Hb)$, $\loc_{\acl(Htw)}(b,z)$ is of general type. By Corollary~\ref{addgentype}(2), $V'$ is of general type. If $r=0$, we simply take $V'=V$.

Choose a tuple $x$ from $H$ over which a smooth projective model of $V'$ and the birational maps are defined. Spreading out\footnote{Here \emph{spreading out} simply means thinking of the parameters $x$ in the equations defining our projective variety as variables $X$ ranging over $\loc_{\ol{\QQ}}(x)$. Since the smooth locus of the resulting morphism is open, the condition that it be smooth at every point of the fiber over $X$ is definable over $\ol{\QQ}$. This condition holds at the generic point $x$, so by quantifier elimination in $\mathrm{ACF}_0$ it holds on a nonempty Zariski open subset of $\loc_{\ol{\QQ}}(x)$.} over a smooth nonempty open $S$ of $\loc_{\ol{\QQ}}(x)$ gives a smooth projective family $\mc X\to S$ whose fiber at $x$ is the chosen model over $H\ol{\QQ}$.
By Lemma~\ref{admissiblefamilies}, after shrinking $S$ all fibers are geometrically integral and of general type.

Fix $m$ as in Lemma~\ref{pointedmoduli} for this family over $\CC$. Given $A\sa D$ and $(b_i,z_i)$ as in the statement, choose a copy of $\CC$ in $\mc U$ with transcendence basis $P$ over $\ol{\QQ}$ algebraically independent over $D$.

Let $A'=\acl(AP)$, so $\CC\subseteq A'$. Since $D\ld A A(P)$ and $D(P)/A(P)$ is regular, $D\ld A A'$. Thus $A'\sa DA'$ by Corollary~\ref{strongproperties}(4).

Lift each $(b_i,z_i)$ to a generic point $p_i$ of $\mc X_x$. The roots adjoined above belong to $A'$ since $b_i$ is in $A$. Thus
\[p_i\in A'H(z_i)\qquad\text{and}\qquad z_i\in H(p_i).
\]
By the choice of $P$, $x$ is generic over $\CC$ on $S$ and the $(b_i,z_i)$ remain independent generics over $H\CC$. Since $V'\to V$ is generically finite, the $p_i$ are independent generics of $\mc X_x$ over $H\CC$.

Take $q$ as in Lemma~\ref{pointedmoduli}. Then $q\in DA'$ and $\loc_{A'}(q)$ is of general type by Lemma~\ref{specgentype}. Thus $q\in A'$ by Lemma~\ref{teststrong}.

Since $p_m\in\dcl(\CC xqp_1)$, we have $z_m\in A'H(z_1)$. By $D\ld A A'$,
\[z_m\in D\cap A'H(z_1)=AH(z_1).\qedhere
\]
\end{proof}

\begin{prop}\label{strongcompositum}
Let $M$ and $L$ be subfields of $N$ with $L\sa N$, and let $F$ be a subfield of $M\cap L$. Suppose that for every quantifier-free ring formula $\varphi(b,z)$ over $M$, with either tuple possibly empty,
\begin{equation}\tag{E}\label{existpairs}
\exists b\in L\,\exists z\in N\ \varphi(b,z)
\quad\Longrightarrow\quad
\exists b\in F\,\exists z\in M\ \varphi(b,z).
\end{equation}
Then $M\ld F L$ and $ML\sa N$.
\end{prop}

\begin{proof}
By~\eqref{existpairs} with $z$ empty, any tuple from $M$ linearly dependent over $L$ is already linearly dependent over $F$. Thus $M\ld F L$ and $M\cap L=F$. Taking $b$ empty gives $M\preceq_\exists N$, so $N/M$ is regular.

If $ML\sa N$ fails, take a tuple $z$ from $N$ outside $ML$ such that $\loc_{ML}(z)$ is of general type, by Lemma~\ref{teststrong}. Choose $b$ from $L$ so that the ideal of $\loc_{ML}(z)$ has generators over $M(b)$. Then
\[\loc_{M(b)}(z)_{ML}=\loc_{ML}(z),
\]
so $\loc_{M(b)}(z)$ is of general type. By regularity, $V=\loc_M(b,z)$ is geometrically integral and has positive dimension since $z\notin M$. Fix $m\geq 2$ as in Lemma~\ref{recovery} with $H=M$.

Every nonempty open subset of $V$ defined over $M$ contains $(b,z)$, so by~\eqref{existpairs} it meets
\[S=\{(b',z')\in V(M):b'\in F\}.
\]
Thus $S$ is Zariski dense in $V$, also over $N$ by expanding coefficients in an $M$-basis of $N$.

Take a sufficiently saturated elementary extension
\[(N,L,M)\preceq(D,A,M^*).
\]
By Proposition~\ref{strongpairs}, $A\sa D$. The quantifier-free type of a generic of $V^{m-1}$ over $N$ is finitely satisfiable in $S^{m-1}$. Since $F=M\cap L$, we obtain independent generics $(b_i,z_i)$ of $V$ over $N$ in $M^*$ with $b_i$ in $A$, for $1\leq i<m$.

Letting $(b_m,z_m)=(b,z)$ gives $m$ independent generics over $M$. By Lemma~\ref{recovery},
\[z=z_m\in MA(z_1)\subseteq M^*A.
\]
Fix an expression for $z$ as rational functions over $\QQ$ of tuples from $M^*$ and $A$. The existence of such tuples with the denominators nonzero is first-order in the triple. By elementarity $z\in ML$, a contradiction.
\end{proof}

\subsection{\texorpdfstring{$C$}{C}-strong subfields}

\begin{cor}\label{constantfieldstrong}
Let $D\models T$. Then $C(D)$ is the smallest subfield of $D$ for which $D$ is an admissible extension. 
\end{cor}

\begin{proof}
Since $\ol{\QQ}\sa K$ by Proposition~\ref{strongstage} and $(D,C(D))\equiv(K,\ol{\QQ})$, we have $C(D)\sa D$ by Proposition~\ref{strongpairs}.

Now suppose $A\sa D$. We want to show $C(D)\subseteq A$. So fix $u\in C(D)$ and choose $v\in D$ such that $v^2=u^5-1$. By Lemma~\ref{defconstants}, $u,v\in A$.
\end{proof}

\begin{defn}\label{strongsubstructure}
Let $A$ be a subfield of $D\models T$. We say that $A$ is a \emph{$C$-strong subfield} of $D$, written $A\leq_C D$, if
\begin{enumerate}
\item $A\cap C(D)$ is algebraically closed,
\item $A\ld{A\cap C(D)}C(D)$, and
\item $AC(D)\sa D$.
\end{enumerate}
\end{defn}

If $A\leq_C D$, then
\[
A\cap C(D)=C(A)=\{u\in A:\exists v\in A\ (v^2=u^5-1)\}.
\]
One inclusion follows from the algebraic closedness of $A\cap C(D)$ and the other from the definition of $C(D)$. Thus any field isomorphism between $C$-strong subfields preserves the constants.

\begin{cor}\label{strongextension}
Let $M$ and $N$ be models of $T$ with $M\preceq_\exists N$. Then $M\ld{C(M)}C(N)$ and $MC(N)\sa N$. Moreover, if $A\leq_C M$, then $A\leq_C N$.
\end{cor}

\begin{proof}
By Corollary~\ref{constantfieldstrong}, $C(N)\sa N$. Since membership in $C(N)$ is existentially definable by~\eqref{constants}, $M\preceq_\exists N$ gives~\eqref{existpairs} with $F=C(M)$ and $L=C(N)$. The first assertion follows by Proposition~\ref{strongcompositum}.

For the second assertion, suppose $A\leq_C M$. Then $A\ld{C(A)}C(N)$ by transitivity, so $A\cap C(N)=A\cap C(M)$. Since $AC(M)\sa M$ and $M\ld{AC(M)}AC(N)$, Corollary~\ref{strongproperties} gives $AC(N)\sa MC(N)\sa N$.
\end{proof}

\subsection{Partial elementary maps}\label{partialmaps}
To show stability of $T$, we first work towards characterizing partial elementary maps in $T$. By the density axiom~\eqref{density}, any admissible variety over $M$ has a generic point in some elementary extension $N$. To be able to extend partial elementary maps from $M$ to $N$, we need this generic point to remain generic over $MC(N)$ and we need $N$ to be an admissible extension of the field generated by this point over $MC(N) $. This is the content of the next lemma.

\begin{lem}\label{adjoingeneric}
Let $M\models T$ and let $X$ be admissible over $M$. There are $N\succeq M$ and $v\in X(N)$ generic over $MC(N)$ such that $MC(N)(v)\sa N$.
\end{lem}

\begin{proof}
If $\dim X=0$, take $N=M$. Otherwise, by taking a transcendence basis $t$ and  primitive element $y$ for $M(X)/M$, we may replace $X$ by a birational hypersurface $P(t,y)=0$ with $P$ absolutely irreducible of $y$-degree $d>0$.

Let $\Delta$ range over finite subsets of the elementary diagram of $M$ containing the quantifier-free conditions on the coefficients of $P$ expressing absolute irreducibility, $y$-degree $d$ and admissibility, using Lemma~\ref{admissiblefamilies}.

Since $M\equiv K$, we can realize each $\Delta$ in $K$. Take a stage $B_\Delta$ containing the images of all elements of $M$ named in $\Delta$. The resulting hypersurface $P_\Delta(t,y)=0$ is admissible over $B_\Delta$. By Proposition~\ref{strongstage}, at the next stage we obtain a generic point $(t_\Delta,y_\Delta)$ over $B_\Delta$ with
\[B_\Delta(t_\Delta,y_\Delta)\sa K.
\]

Let $I$ be the set of all such $\Delta$. Since $I$ is closed under finite unions, there is an ultrafilter $\mc D$ on $I$ such that for every $\Delta\in I$,
\[\{\Delta'\in I:\Delta\subseteq\Delta'\}\in\mc D.
\]

For each $a\in M$, let $a_\Delta$ be the interpretation of $a$ in our chosen realization of $\Delta$ in $K$ if $a$ is named in $\Delta$, and let $a_\Delta=0$ otherwise. By \L o\'s's theorem, the map
\[a\longmapsto [a_\Delta]_{\mc D} \] is an elementary embedding of $M$ into $N=K^{\mc D}$. Identifying $M$ with its image, let

\[
B=\prod_{\mc D}B_\Delta,
\qquad R=\prod_{\mc D}B_\Delta(t_\Delta),
\qquad (t,y)=[(t_\Delta,y_\Delta)]_{\mc D}.
\]
By~\eqref{constants}, $C(N)=\prod_{\mc D}\ol{\QQ}$, so $MC(N)\subseteq B$. Since $t$ is algebraically independent over $B$ and $P$ is absolutely irreducible, $(t,y)$ is generic on $X$ over $B$.

The powers $1,y_\Delta,\ldots,y_\Delta^{d-1}$ form a basis over $B_\Delta(t_\Delta)$ in every factor, so by Proposition~\ref{strongpairs},
\[R(y)=\prod_{\mc D}B_\Delta(t_\Delta,y_\Delta)\sa N.
\]

However, $R$ need not be equal to $B(t)$, since the degrees of the numerators and denominators of rational functions in $t_\Delta$ need not be bounded independently of $\Delta$.

We claim that $B(t)\sa R$. Since the affine line is admissible by L\"uroth's theorem, adjoining one variable at a time gives $B_\Delta\sa B_\Delta(t_\Delta)$. Thus $B\sa R$ by Proposition~\ref{strongpairs}. Apply Proposition~\ref{strongcompositum} to
\[(\ol{\QQ}(t),\ol{\QQ})\subseteq(R,B),
\]
using the diagonal copy of $\ol{\QQ}$.

To check~\eqref{existpairs}, let $\varphi(b,z)$ be a quantifier-free ring formula over $\ol{\QQ}(t)$ having a solution in $(R,B)$ with $b$ from $B$. For almost all $\Delta$ there is a solution in $(B_\Delta(t_\Delta),B_\Delta)$ with $t$ interpreted as $t_\Delta$. Fix one such $\Delta$ and write the coordinates as rational functions of $t_\Delta$, taking constants for those required to lie in $B_\Delta$.

Clearing denominators and comparing coefficients gives a finite Boolean combination of polynomial conditions over $\ol{\QQ}$ on the coefficients, including nonvanishing of the denominators. Since $\ol{\QQ}$ is algebraically closed, these conditions have a solution in $\ol{\QQ}$, giving the required solution in $(\ol{\QQ}(t),\ol{\QQ})$.

Since $R/B(t)$ is regular, $R\ld{B(t)}B(t,y)$. Thus $B(t,y)\sa R(y)$ by Corollary~\ref{strongproperties}(4).

By Corollary~\ref{strongextension}, $MC(N)\sa N$, so $MC(N)\sa B$. By genericity,
\[B\ld{MC(N)}MC(N)(t,y).
\]
Another application of Corollary~\ref{strongproperties} gives
\[MC(N)(t,y)\sa B(t,y)\sa R(y)\sa N.\qedhere
\]
\end{proof}

\begin{lem}\label{witness}
Let $M,N\models T$, let $A\leq_C M$ and let $f:A\to N$ be a field embedding. For any tuple $a$ from $A$ and any existential ring formula $\varphi$,
\[M\models\varphi(a)\quad\Longrightarrow\quad N\models\varphi(f(a)).
\]
\end{lem}

\begin{proof}
First, $A\preceq_\exists AC(M)$. Indeed, write a solution in $AC(M)$ of a finite system of equations and inequations over $A$ as rational functions over $A$ of a tuple $c$ from $C(M)$. Clear denominators and expand coefficients in a $C(A)$-basis of $A$. Since $A\ld{C(A)}C(M)$, a polynomial vanishes at $c$ if and only if all its coefficient polynomials over $C(A)$ vanish there.

Thus the conditions on $c$, including nonvanishing of the denominators, define a nonempty constructible set over $C(A)$. Since $C(A)$ is algebraically closed, this set has a $C(A)$-point.

By compactness, $f$ extends to an embedding $g:AC(M)\to N'$ for some $N'\succeq N$. Write $\varphi(a)=\exists y\,\psi(a,y)$ with $\psi$ quantifier-free and take a witness $b$ in $M$. Since $AC(M)\sa M$, $\loc_{AC(M)}(b)$ is admissible and $\psi(a,y)$ holds on a nonempty open subset.

Transporting this open by $g$ and extending scalars to $N'$ gives a nonempty open of an admissible variety by Lemma~\ref{admissiblefamilies}. By~\eqref{density} it has an $N'$-point. Thus $N'\models\varphi(f(a))$, so $N\models\varphi(f(a))$.
\end{proof}

The next lemma gives the extension property needed to show that every isomorphism between $C$-strong subfields of models of $T$ is partial elementary.

\begin{lem}[cf.~{\cite[Lemma~4.5]{JY}, \cite[Lemma~7.3]{SY}}]\label{extendiso}
Let $A\leq_C M$ and $A'\leq_C N$, where $M,N\models T$. If $f:A\to A'$ is a field isomorphism, then there are $N'\succeq N$ and an embedding $g:M\to N'$ extending $f$ such that $g(M)\leq_C N'$.
\end{lem}

\begin{proof}
Pass to a sufficiently saturated elementary extension of $N$, still denoted by $N$. By Corollary~\ref{strongextension}, $A'$ remains a $C$-strong subfield of $N$. 

Since $f(C(A))=C(A')$, extend $f|_{C(A)}$ to an embedding $C(M)\to C(N)$. By linear disjointness on both sides this gives an embedding $AC(M)\to A'C(N)$. Identify $AC(M)$ with its image.

By Corollary~\ref{strongextension}, it suffices to realize the universal diagram of $M$ over $AC(M)$, since the resulting embedding has existentially closed image. Note that a field isomorphism between subfields of models of $T$ preserves universal formulas provided its image is $C$-strong, by Lemma~\ref{witness} applied to the inverse isomorphism.

Let $b$ list the parameters outside $AC(M)$ in a finite part of this diagram. Since $AC(M)\sa M$, $X=\loc_{AC(M)}(b)$ is admissible. Applying Lemma~\ref{adjoingeneric} to $X_N$, take $N'\succeq N$ and $b'$ generic on $X$ over $NL$, where $L=C(N')$, such that
\[NL(b')\sa N'.
\]

Let $D=AC(M)(b')$. By Corollary~\ref{strongextension}, $A$ is a $C$-strong subfield of $N'$. Thus $A\ld{C(A)}L$, so $AC(M)\ld{C(M)}L$. By genericity, $D\ld{AC(M)}NL$. It follows that $D\ld{C(M)}L$ and $D\cap L=C(M)$.

Also $AL\sa N'$, so $AL\sa NL$. Since $AL(b')\ld{AL}NL$, Corollary~\ref{strongproperties} gives
\[DL=AL(b')\sa NL(b')\sa N'.
\]
Thus $D\leq_C N'$.

Apply Lemma~\ref{witness} to the embedding of $D$ into $M$ taking $b'$ to $b$ over $AC(M)$. If a universal formula in the finite part failed at $b'$ in $N'$, its negation would hold at $b$ in $M$. Thus every finite part is realized in $N$ by elementarity. The result follows by compactness.
\end{proof}

\begin{prop}\label{partialelem}
Every field isomorphism between $C$-strong subfields of models of $T$ is partial elementary.
\end{prop}

\begin{proof}
We argue by induction on formulas. The quantifier-free case and the Boolean operations are immediate.

Let $f:A\to A'$ be such an isomorphism, with $A\leq_C M$ and $A'\leq_C N$. Suppose $M\models\exists y\,\varphi(a,y)$ for a tuple $a$ from $A$ and take a witness $b$. By Lemma~\ref{extendiso}, extend $f$ to an embedding $g:M\to N'$ with $N'\succeq N$ and $g(M)\leq_C N'$.

By induction, $N'\models\varphi(f(a),g(b))$, so $N\models\exists y\,\varphi(f(a),y)$. For the converse apply the same argument to $f^{-1}$.
\end{proof}

\begin{prop}\label{elemcriterion}
Let $M$ and $D$ be models of $T$ with $M\subseteq D$. The following are equivalent.
\begin{enumerate}[$(1)$]
\item $M\preceq D$.
\item $M\preceq_\exists D$.
\item $M\ld{C(M)}C(D)$ and $MC(D)\sa D$.
\end{enumerate}
\end{prop}

\begin{proof}[Proof of Proposition~\ref{elemcriterion}]
$(1)\Rightarrow(2)$ is immediate.

$(2)\Rightarrow(3)$ follows from Corollary \ref{strongextension}.

$(3)\Rightarrow(1)$ By linear disjointness, $M\cap C(D)=C(M)$. Since $C(M)$ is algebraically closed and $MC(D)\sa D$, $M\leq_C D$. Applying Proposition~\ref{partialelem} to the identity on $M$, viewed as a map from $M$ into $D$, gives $M\preceq D$.
\end{proof}

Let $T^*$ be the definitional expansion of $T$ by a predicate for each existential ring formula. Every embedding between models of $T^*$ preserves and reflects existential ring formulas, so is elementary by Proposition~\ref{elemcriterion}. Thus $T^*$ is model complete and is the model companion of its universal part.

\subsection{Separating $K$ from fields of positive characteristic}

Once we have established stability for $\text{Th}(K)$, it will follow from \cite[Theorem 5.1]{CFTY} that $K$ satisfies a sentence in the language of rings that fails in any field of positive characteristic. Note that since $\ol{\QQ}$ is  algebraically closed, $K$ and $\ol{\QQ}$ satisfy the same existential sentences. By the Lefschetz principle, it follows that no existential sentence separates $K$ from all fields of positive characteristic. As we observe next, however, this can be done with an $\exists\forall$-sentence. 

\begin{prop}
The following $\exists\forall$-sentence in the language of rings holds in $K$ and fails in any field of positive characteristic.
\[
\exists t\,\forall u\,\forall v\,
\left[
\begin{gathered}
1+1\neq 0\ \wedge\ u^2\neq t\ \wedge\
u^2\neq 1-t\ \wedge\ u^2\neq t(1-t)\\
{}\wedge\
\big(tu^4+(1-t)v^4=1
\ \longrightarrow\ u^4=v^4=1\big)
\end{gathered}
\right].
\]
\end{prop}
\begin{proof}
Suppose that the sentence holds in a field of characteristic $p>0$ witnessed by some $a$. Since $p\neq 2$, take $n=(p^2-1)/4$, $u=a^n$, and $v=(1-a)^n$. Then
\[
au^4+(1-a)v^4=a^{p^2}+(1-a)^{p^2}=1.
\]
So $u^4=1$, meaning that $a^{p^2}=a$, so $a$ is algebraic over $\mathbb{F}_p$. But $a$ and $1-a$ are both nonsquares in $\mathbb{F}_p(a)$ by choice, so their product is a square, a contradiction.
To show that it holds in $K$, take $t$ as in the proof of Corollary~\ref{squareclasses}. Since $\ol{\QQ}(t)\sa K$, $t,1-t,t(1-t)$ are nonsquares in $K$. Suppose that for some $u,v \in K$ we have $tu^4+(1-t)v^4=1$. The projective closure of the affine curve (with $u,v$ as variables) over $\ol{\QQ}(t)$ is a smooth plane curve with genus $3$. So $u,v\in \ol{\QQ}(t)$ by Lemma~\ref{teststrong}.

Let $f=tu^4$, so we have $1-f=(1-t)v^4$. Since $1-t$ is nonsquare, $u\neq0$.
Since $\ord_0(f)=1+4\ord_0(u)$, $f$ is nonconstant.
Every point of $f^{-1}(\{0,1,\infty\})\setminus \{0,1,\infty\}$ has ramification index divisible by $4$. For $S=\{0,1,\infty\}$, Riemann-Hurwitz gives

\[ 
|f^{-1}(S)| =3d-\sum_{x\in f^{-1}(S)}(e_x-1) \geq 3d-(2d-2)=d+2,
\]
where $d$ is the degree of $f$ as a rational function. Hence at least $d-1$ points have ramification index at least $4$. So $2d-2\geq 3(d-1)$, giving $d=1$. So $f$ is a M\"obius transformation. Since
\[
\ord_0(f)\equiv\ord_1(1-f)\equiv 1\pmod 4\quad \text{and}\quad
\ord_\infty(f)\equiv -1\pmod 4,
\]
 $f$ fixes $0,1,\infty$ and is therefore
the identity. Thus $u^4=v^4=1$.
\end{proof}

We also note that the previous result gives another proof that $K$ is not large (cf. Remark \ref{rem:notlarge}). Indeed, suppose a field $F$ satisfies the sentence in the proposition, witnessed by some $t$. Let $X$ be the smooth geometrically integral affine curve defined by $tu^4+(1-t)v^4=1$. Then $X$ has the rational point $(1,1)$, but every rational point satisfies $u^4=v^4=1$. Hence $X$ has at most $16$ rational points.

\section{Stability}\label{stability}\label{wrapup}

\subsection{Stability via counting types}

\begin{lem}\label{paircompositum}
Let $N\preceq D\models T$, let $k=C(D)$ and suppose $(M,B)\preceq(D,N)$ in the language of pairs. Then $M\ld B N$ and
\begin{equation}\label{counttypes}
MN\ld{C(M)C(N)}k,\qquad MNk\sa D.
\end{equation}
In particular, $MN\acl(C(M)C(N))\leq_C D$.
\end{lem}

\begin{proof}
By elementarity of the pairs, $M\preceq D$ and $B=M\cap N\preceq N$, the latter by relativizing formulas to the predicate for the distinguished subfield. Now suppose $a_1,\ldots,a_n\in M$ are linearly dependent over $N$. The existence of $x_1,\ldots,x_n$ in the distinguished subfield, not all zero, such that
\[\sum_{i=1}^n x_i a_i=0
\]
is a first-order condition in the language of pairs with parameters from $M$. By elementarity of $(M,B)\preceq(D,N)$, there are such $x_1,\ldots,x_n$ in $B$. Thus $M\ld B N$.

By Corollary~\ref{strongextension}, $Nk\sa D$. We apply Proposition~\ref{strongcompositum} with ambient field $D$, $L=Nk$ and $F=BC(M)$. Note that $BC(M)\subseteq M\cap Nk$. To check~\eqref{existpairs}, let $\varphi(b,z)$ be a quantifier-free ring formula over $M$ and suppose $D\models\varphi(b,z)$ for some $b$ from $Nk$ and $z$ from $D$. Write $b=r(n,u)$ for tuples $n$ from $N$ and $u$ from $k$ and rational functions $r$ over $\QQ$. The assertion
\[\exists n\in N\,\exists u\in k\,\exists z\ \varphi(r(n,u),z),\]
with the denominators nonzero, is first-order in $(D,N)$ by~\eqref{constants}. Since $(M,B)\preceq(D,N)$, there are tuples $n'$ from $B$, $u'$ from $C(M)$ and $z'$ from $M$ such that
\[M\models\varphi(r(n',u'),z'). \]
Since $r(n',u')$ belongs to $BC(M)$, this proves~\eqref{existpairs}.

Thus $MNk\sa D$ and $M\ld{BC(M)}Nk$. Enlarging the base to $NC(M)$ gives
\[MN\ld{NC(M)}Nk. \]
Also $N\ld{C(N)}k$ by Corollary~\ref{strongextension}, so $NC(M)\ld{C(M)C(N)}k$. Transitivity of linear disjointness gives~\eqref{counttypes}.

Let $c=\acl(C(M)C(N))\subseteq k$. Then $MNc\ld c k$, so $MNc\cap k=c$. Since $(MNc)k=MNk\sa D$, $MNc\leq_C D$.
\end{proof}

\begin{proof}[Proof of Theorem~\ref{mainthm}]
By construction, $K$ is countable of characteristic zero. By Corollary~\ref{squareclasses}, it is not algebraically closed.

Let $N\models T$ and take a sufficiently saturated $D\succeq N$. For each $a\in D$, take by L\"owenheim--Skolem a countable elementary substructure
\[(M,B)\preceq(D,N)\qquad\text{with }a\in M.
\]
We claim that $\tp(a/N)$ is determined by $B\subseteq N$ and the isomorphism type of $(M,a)$ over $B$.

Suppose $(M',B)\preceq(D,N)$ and $f:M\to M'$ is an isomorphism over $B$ taking $a$ to $a'$. By Lemma~\ref{paircompositum}, $f$ and the identity on $N$ extend to an isomorphism $MN\to M'N$. This takes $C(M)C(N)$ onto $C(M')C(N)$ by definability of the constants. Extend its restriction to an isomorphism
\[c=\acl(C(M)C(N))\longrightarrow c'=\acl(C(M')C(N)).
\]
By~\eqref{counttypes}, $MN\ld{C(M)C(N)}c$ and $M'N\ld{C(M')C(N)}c'$. Thus the two isomorphisms give an isomorphism $MNc\to M'Nc'$ over $N$.

Both fields are $C$-strong subfields of $D$ by Lemma~\ref{paircompositum}. By Proposition~\ref{partialelem} the isomorphism is partial elementary, so $\tp(a/N)=\tp(a'/N)$.

There are at most $|N|^{\aleph_0}$ choices of $B$ and, for each $B$, at most $2^{\aleph_0}$ isomorphism types of $(M,a)$ over $B$. Thus
\[|S_1(N)|\leq |N|^{\aleph_0}.
\]
This establishes stability of $T$. 
\end{proof}

\subsection{Characterization of forking}
In this subsection, we characterize the non-forking independence relation in $T$. 

Since $T$ is stable, we will characterize coheir independence. We work in a monster model $\mathcal{C}$ of $T$, and all subsets or tuples are small. We use $\acl_T$ to denote the model-theoretic algebraic closure in $T$ and $\acl$ to denote the field-theoretic algebraic closure. Let $k=C(\mathcal{C})$. If $F$ is a relatively algebraically closed subfield of $\mathcal{C}$, then $C(F)=k\cap F$ since any witness to the defining formula is algebraic over $F$. We use type to mean type computed in $T$.

We first see that the field of constants is stably embedded with the structure of an algebraically closed field; we then use it to argue that subfields $F$ with $\acl_T(F)=F$ are $C$-strong.
\begin{lem}\label{lem:stableembedded} 
 $k$ is stably embedded in $\mathcal {C}$, and its induced structure is that of a pure algebraically closed field. 
 \end{lem}
\begin{proof}
    Let $M\preceq\mathcal C$ be small. By Corollary~\ref{strongextension}, $M\ld{C(M)}k$ and $Mk\sa\mathcal C$. Thus every automorphism of $k$ over $C(M)$ extends by the identity on $M$ to an automorphism of $Mk$, which is partial elementary by Proposition~\ref{partialelem}. Hence $\mathrm{qftp}(a/C(M))\wedge C(x)\models \mathrm{tp}(a/M)$ for tuples $a\in k$, which is what we need.
\end{proof}
\begin{lem}\label{lem:aclstrong}
Let $F$ be a small subfield of $\mathcal C$ with $\acl_T(F)=F$. Then $F\leq_C \mathcal C$, i.e.,
\[
F\ld{C(F)}k\qquad\text{and}\qquad Fk\sa\mathcal C.
\]
\end{lem}

\begin{proof}
Let $R=\mathcal C\cap\acl(Fk)$. We verify Condition~\eqref{existpairs} in Proposition~\ref{strongcompositum} for $(F,C(F))\subseteq(R,k)$. Let $\varphi(x,y)$ be a quantifier-free formula over $F$ and suppose $\mathcal C\models\varphi(b,z)$ for some $b\in k^m$ and $z=(z_1,\ldots,z_n)\in R^n$. Since $R=\mathcal C\cap\acl(Fk)$, enlarging $b$ if necessary, we may assume $z\in\acl(Fb)$. For each $i\in\{1,\ldots ,n\}$, choose $P_i(x,Y)\in F[x,Y]$ such that $P_i(b,z_i)=0$ and $P_i(b,Y)$ is not constantly zero. Put 
\[ 
X=\left\{x\in k^m: \exists y\in\mathcal C^n\, \left(\varphi(x,y)\wedge \bigwedge_{i=1}^n \big(P_i(x,y_i)=0\big)\right) \right\}. 
\] 
Since $X$ is nonempty and $F$-definable, Lemma~\ref{lem:stableembedded} and $\acl_T(F)=F$ give $X\cap C(F)^m\neq\emptyset$. Take $b'\in X\cap C(F)^m$ and a corresponding witness $z'$. Then \[ z'\in\acl(Fb')\cap\mathcal C=\acl(F)\cap\mathcal C=F. \] This verifies~\eqref{existpairs}. Since $k\sa R$, Proposition~\ref{strongcompositum} gives \[ F\ld{C(F)}k\qquad\text{and}\qquad Fk\sa R. \] As $R/Fk$ is both algebraic and regular, $R=Fk$.

It remains to show $Fk\sa\mathcal C$. Suppose otherwise. Lemma~\ref{teststrong} gives a tuple $z \in \mathcal C\setminus Fk$ such that $\loc_{Fk}(z)$ is of general type. Choose a finite tuple $b \in k$ such that the ideal of $\loc_{Fk}(z)$ is defined over $F(b)$. Then $\loc_{F(b)}(z)$ is of general type. By regularity of $\mathcal C/F$, $V=\loc_F(b,z)$ is geometrically integral.

Choose a transcendence basis $t$ of $F(b,z)/F$ among the coordinates of $(b,z)$. We claim that the orbit of $t$ under $\operatorname{Aut}(\mathcal C/F)$ is Zariski dense in $\mathbb A^{|t|}$. Otherwise, take a nonzero polynomial $P\in\mathcal C[X]$ vanishing on this orbit with the least number of monomials, and normalize one of its coefficients to be $1$. For every $\sigma\in\operatorname{Aut}(\mathcal C/F)$, the polynomial $P-\sigma(P)$ vanishes on the entire orbit with fewer monomials. Thus $P=\sigma(P)$, so $P\in F[X]$, contradicting the algebraic independence of $t$ over $F$. By saturation, we can therefore choose arbitrarily many conjugates $(b_i,z_i)$ of $(b,z)$ over $F$, starting with $(b,z)$, such that the corresponding tuples $t_i$ are jointly algebraically independent over $F$. Thus the $(b_i,z_i)$ are independent generics of $V$ over $F$.

Choose $m$ sufficiently large and take $(b_i,z_i)_{i=1}^m$ as above with $(b_1,z_1)=(b,z)$. Since each $b_i$ belongs to $k$, we may apply Lemma~\ref{recovery} with $A=k$ and $H=F$. We observe that its proof also gives $z_i\in\acl(Fk)$ for every $i$. Indeed, in the notation of Lemma~\ref{recovery}, each $p_i$ is a lift of $(b_i,z_i)$ under the generically finite rational map $\mc X_x\dashrightarrow V$ defined over $F$. In particular, $z_i\in F(p_i)$. By the proof of Lemma~\ref{pointedmoduli}, the orbit of $p=(p_1,\ldots,p_m)$ over $\CC xq$ is finite, since the birational automorphism group of $\mc X_x$ is finite. Thus $p\in\acl(\CC xq)$. As $\CC\subseteq A'$, $x\in F$ and $q\in A'$, we obtain 
\[
z_i\in F(p_i)\subseteq\acl(FA'). 
\] 
Since $\mathcal C\ld k A'$, we have $\mathcal C\ld{Fk}FA'$, so $z_i\in\acl(Fk)$. In particular, $z=z_1\in\mathcal C\cap\acl(Fk)=Fk$, a contradiction.
\end{proof}
\begin{prop}\label{prop:coheirovermodels}
Let $F\preceq \mathcal{C}$ and $a,b$ be tuples. Let $A=\acl_T(Fa)$ and $B=\acl_T(Fb)$. Then $\tp(a/Fb)$ is finitely satisfiable in $F$ if and only if
\begin{equation}\label{coheirconditions}
A\ld F B,\quad AB\ld{C(A)C(B)}k,\quad \text{and} \quad ABk\preceq_a\mathcal C.
\end{equation}
\end{prop}
\begin{proof}
   Suppose $\tp(a/Fb)$ is finitely satisfiable in $F$. Take a small
model $N$ containing $Fb$. There is a small elementary extension $(N,F)\preceq(P,M)$ in the language of pairs of fields with $a'\in M$ realizing $\tp(a/Fb)$. Choose an elementary embedding of $P$ into $\mathcal{C}$ over $Fb$ sending $a'$ to $a$. Thus $A\subseteq M$ and $B\subseteq N$.

Lemma~\ref{paircompositum} and its proof give
\[
M\ld F N,\qquad N\ld{FC(N)}MC(P),\qquad MNC(P)\preceq_a P.
\]
In particular $MC(P)\ld{FC(P)}NC(P)$. Since $P\ld{C(P)}k$ and $Pk\preceq_a\mathcal C$ by Corollary~\ref{strongextension}, base change from $C(P)$ to $k$ gives
\[
Mk\ld{Fk}Nk\qquad\text{and}\qquad MNk\preceq_a\mathcal C.
\]

Now $A\ld F B$ and $Ak\ld{Fk}Bk$. By Lemma~\ref{lem:aclstrong}, $A,B\leq_C \mathcal{C}$. Thus $A\ld{C(A)}k$ gives $A\ld{FC(A)}Fk$. By transitivity, $A\ld{FC(A)}Bk$. Enlarging the base to $BC(A)$ gives
\[AB\ld{BC(A)}Bk.
\]
Combining this with $BC(A)\ld{C(A)C(B)}k$ gives the second condition in~\eqref{coheirconditions}.
Finally, free base change from $Ak\preceq_a Mk$ and $Bk\preceq_a Nk$ gives the last condition:
\[
ABk\preceq_a MBk\preceq_a MNk\preceq_a\mathcal C.
\]

Conversely, since coheirs always exist, take $a'\equiv_F a$ with $\tp(a'/Fb)$ finitely satisfiable in $F$, and set $A'=\acl_T(Fa')$. By the forward implication of the proposition $A',B$ satisfy~\eqref{coheirconditions}, and $A,B$ satisfy the same condition by assumption. As in the proof of Theorem~\ref{mainthm}, a $B$-isomorphism $AB\to A'B$ taking $a$ to $a'$ extends an isomorphism
\[
AB\acl(C(A)C(B))\longrightarrow A'B\acl(C(A')C(B)).
\]
Since $C(A)C(B)\subseteq\acl(C(A)C(B))\subseteq k$, it follows from $AB\ld{C(A)C(B)}k$ in~\ref{coheirconditions} that
\[
AB\acl(C(A)C(B))\ld{\acl(C(A)C(B))}k.
\]
In particular, $AB\acl(C(A)C(B))\cap k=\acl(C(A)C(B))$. Since $ABk\preceq_a\mathcal C$, we have $AB\acl(C(A)C(B))\leq_C \mathcal C$, and similarly for $A'B\acl(C(A')C(B))$. Proposition~\ref{partialelem}
gives $a\equiv_{Fb}a'$, as desired.
\end{proof}
Since $T$ is stable, non-forking is equivalent to finite satisfiability over models. Thus  Proposition~\ref{prop:coheirovermodels} gives a concrete algebraic characterization of non-forking over models.

\bibliographystyle{amsplain}
\bibliography{references.bib}

@article{CherlinShelah1980,
  author  = {Cherlin, Gregory L. and Shelah, Saharon},
  title   = {Superstable fields and groups},
  journal = {Ann. Math. Logic},
  volume  = {18},
  number  = {3},
  year    = {1980},
  pages   = {227--270},
  doi     = {10.1016/0003-4843(80)90006-6}
}

@article{Macintyre1971,
  author  = {Macintyre, Angus},
  title   = {On {$\omega_1$}-categorical theories of fields},
  journal = {Fund. Math.},
  volume  = {71},
  number  = {1},
  year    = {1971},
  pages   = {1--25},
  doi     = {10.4064/fm-71-1-1-25}
}

@article{ShelahStronglyDependent,
  author        = {Shelah, Saharon},
  title         = {Strongly dependent theories},
  journal       = {Israel Journal of Mathematics},
  year          = {2014},
  volume        = {204},
  pages         = {1--83},
  doi           = {10.1007/s11856-014-1111-2}
}

@misc{JohnsonYe2026,
  author        = {Johnson, Will and Ye, Jinhe},
  title         = {Strongly stable fields},
  year          = {2026},
  howpublished  = {arXiv:2610.41430 [math.LO]},
  eprint        = {2610.41430},
  archivePrefix = {arXiv},
  primaryClass  = {math.LO},
  url           = {https://arxiv.org/abs/2610.41430}
}

@article{KrupinskiPillay2011,
  author  = {Krupi{\'n}ski, Krzysztof and Pillay, Anand},
  title   = {On stable fields and weight},
  journal = {J. Inst. Math. Jussieu},
  volume  = {10},
  number  = {2},
  year    = {2011},
  pages   = {349--358},
  doi     = {10.1017/S1474748010000228}
}

@article{HaleviPalacin2019,
  author  = {Halevi, Yatir and Palac{\'i}n, Daniel},
  title   = {The dp-rank of abelian groups},
  journal = {J. Symbolic Logic},
  volume  = {84},
  number  = {3},
  pages   = {957--986},
  year    = {2019},
  doi     = {10.1017/jsl.2018.89}
}

@article{BJK,
  author        = {van Bommel, Raymond and Javanpeykar, Ariyan and Kamenova, Ljudmila},
  title         = {Boundedness in families with applications to arithmetic hyperbolicity},
  journal       = {J. Lond. Math. Soc. (2)},
  volume        = {109},
  number        = {1},
  year          = {2024},
  pages         = {e12847},
  doi           = {10.1112/jlms.12847},
  eprint        = {1907.11225},
  archivePrefix = {arXiv},
  note          = {51 pp., \href{https://arxiv.org/pdf/1907.11225\#page=2}{Theorem~1.3(i)}
                   and \href{https://arxiv.org/pdf/1907.11225\#page=3}{Theorem~1.7}}
}

@article{AJ,
  author        = {Ascher, Kenneth and Javanpeykar, Ariyan},
  title         = {Bounding heights uniformly in families of hyperbolic varieties},
  journal       = {New York J. Math.},
  volume        = {23},
  year          = {2017},
  pages         = {1791--1808},
  url           = {https://nyjm.albany.edu/j/2017/23-80.html},
  eprint        = {1609.05091},
  archivePrefix = {arXiv},
  note          = {\href{https://nyjm.albany.edu/j/2017/23-80v.pdf\#page=15}{Lemma~6.3, p.~1805}}
}

@incollection{Duret1980,
  author    = {Duret, Jean-Louis},
  title     = {Les corps faiblement alg{\'e}briquement clos non s{\'e}parablement clos ont la propri{\'e}t{\'e} d'ind{\'e}pendance},
  booktitle = {Model Theory of Algebra and Arithmetic},
  editor    = {Pacholski, L. and Wierzejewski, J. and Wilkie, A. J.},
  series    = {Lecture Notes in Mathematics},
  volume    = {834},
  publisher = {Springer-Verlag},
  address   = {Berlin},
  year      = {1980},
  pages     = {136--162},
  doi       = {10.1007/BFb0090164}
}

@article{Shelah1975,
  author   = {Shelah, Saharon},
  title    = {The lazy model-theoretician's guide to stability},
  journal  = {Logique et Analyse (N.S.)},
  year     = {1975},
  volume   = {18},
  number   = {71--72},
  pages    = {241--308},
  mrnumber = {0539969},
  url      = {https://shelah.logic.at/papers/54/}
}

@article{Wood1979,
  author  = {Wood, Carol},
  title   = {Notes on the stability of separably closed fields},
  journal = {J. Symbolic Logic},
  volume  = {44},
  number  = {3},
  year    = {1979},
  pages   = {412--416},
  doi     = {10.2307/2273133}
}

@article{Morley1965,
  author  = {Morley, Michael},
  title   = {Categoricity in power},
  journal = {Trans. Amer. Math. Soc.},
  volume  = {114},
  number  = {2},
  year    = {1965},
  pages   = {514--538},
  doi     = {10.1090/S0002-9947-1965-0175782-0}
}

@article{SK,
  author  = {Shioda, Tetsuji and Katsura, Toshiyuki},
  title   = {On {Fermat} varieties},
  journal = {Tohoku Math. J. (2)},
  volume  = {31},
  number  = {1},
  year    = {1979},
  pages   = {97--115},
  doi     = {10.2748/tmj/1178229881}
}

@article{Tsuji,
  author  = {Tsuji, Hajime},
  title   = {Pluricanonical systems of projective varieties
             of general type {II}},
  journal = {Osaka J. Math.},
  volume  = {44},
  number  = {3},
  year    = {2007},
  pages   = {723--764},
  doi     = {10.18910/6697}
}

@article{Takayama,
  author  = {Takayama, Shigeharu},
  title   = {Pluricanonical systems on algebraic varieties
             of general type},
  journal = {Invent. Math.},
  volume  = {165},
  number  = {3},
  year    = {2006},
  pages   = {551--587},
  doi     = {10.1007/s00222-006-0503-2}
}

@book{FJ,
  author    = {Fried, Michael D. and Jarden, Moshe},
  title     = {Field Arithmetic},
  edition   = {Third},
  series    = {Ergebnisse der Mathematik und ihrer Grenzgebiete.
               3. Folge},
  volume    = {11},
  publisher = {Springer-Verlag},
  address   = {Berlin},
  year      = {2008},
  note      = {Revised by Jarden},
  pages     = {xxiv+792},
  isbn      = {978-3-540-77269-9},
  doi       = {10.1007/978-3-540-77270-5},
  mrnumber  = {2445111}
}

@misc{Bejleri,
  author       = {Bejleri, Dori},
  title        = {Rationality questions in algebraic geometry},
  year         = {2022},
  howpublished = {Math 260X lecture notes, Harvard University},
  url          = {https://math.umd.edu/~dbejleri/teaching/math260xsp22/260x_notes.pdf},
  note         = {\href{https://math.umd.edu/~dbejleri/teaching/math260xsp22/260x_notes.pdf\#page=10}{\S2.1, Birational invariance of plurigenera}}
}

@incollection{Milne,
  author    = {Milne, James S.},
  title     = {Abelian varieties},
  booktitle = {Arithmetic Geometry},
  editor    = {Cornell, Gary and Silverman, Joseph H.},
  publisher = {Springer-Verlag},
  address   = {New York},
  year      = {1986},
  pages     = {103--150},
  doi       = {10.1007/978-1-4613-8655-1_5},
  note      = {\href{https://www.jmilne.org/math/articles/1986b.pdf\#page=4}{Lemma~3.2, p.~106}}
}

@misc{Kollar,
  author = {Koll{\'a}r, J{\'a}nos},
  title = {Resolution of Singularities -- {Seattle} Lecture},
  year = {2007},
  eprint = {math/0508332},
  archivePrefix = {arXiv},
  primaryClass = {math.AG}
}

@misc{CFTY,
  author        = {Conant, Gabriel and Freitag, James and Terry, Caroline and Ye, Jinhe},
  title         = {Progress on the {Stable Fields Conjecture}},
  year          = {2026},
  eprint        = {2611.31356v2},
  archivePrefix = {arXiv},
  howpublished  = {\href{https://arxiv.org/abs/2611.31356v2}{arXiv:2611.31356v2}}
}

@article{EJR,
  author  = {Etesse, Antoine and Javanpeykar, Ariyan and Rousseau, Erwan},
  title   = {Algebraic intermediate hyperbolicities},
  journal = {Doc. Math.},
  volume  = {27},
  year    = {2022},
  pages   = {2469--2490},
  doi     = {10.4171/DM/X34},
  note    = {\href{https://ems.press/content/serial-article-files/29312?nt=1\#page=11}{Conjecture~3.4, p.~2479}}
}

@article{FLS,
  author  = {Freitag, James and Li, Wei and Scanlon, Thomas},
  title   = {Differential {Chow} varieties exist},
  journal = {J. Lond. Math. Soc. (2)},
  volume  = {95},
  number  = {1},
  year    = {2017},
  pages   = {128--156},
  doi     = {10.1112/jlms.12002},
  url     = {https://doi.org/10.1112/jlms.12002},
  note    = {with an appendix by William Johnson,
             \href{https://math.berkeley.edu/~scanlon/papers/dcve.pdf\#page=30}{Theorem~A.7(1)}}
}

@article{HM,
  author        = {Hacon, Christopher D. and McKernan, James},
  title         = {Boundedness of pluricanonical maps of varieties of general type},
  journal       = {Invent. Math.},
  volume        = {166},
  number        = {1},
  year          = {2006},
  pages         = {1--25},
  doi           = {10.1007/s00222-006-0504-1},
  eprint        = {math/0504327},
  archivePrefix = {arXiv},
  note          = {\href{https://arxiv.org/pdf/math/0504327\#page=2}{Theorem~1.1}}
}

@article{HMX,
  author        = {Hacon, Christopher D. and McKernan, James and Xu, Chenyang},
  title         = {On the birational automorphisms of varieties of general type},
  journal       = {Ann. of Math. (2)},
  volume        = {177},
  number        = {3},
  year          = {2013},
  pages         = {1077--1111},
  doi           = {10.4007/annals.2013.177.3.6},
  eprint        = {1011.1464},
  archivePrefix = {arXiv},
  note          = {\href{https://arxiv.org/pdf/1011.1464\#page=2}{Theorem~1.1}}
}

@book{Hartshorne,
  author    = {Hartshorne, Robin},
  title     = {Algebraic Geometry},
  series    = {Graduate Texts in Mathematics},
  volume    = {52},
  publisher = {Springer-Verlag},
  address   = {New York},
  year      = {1977},
  doi       = {10.1007/978-1-4757-3849-0},
  url       = {https://doi.org/10.1007/978-1-4757-3849-0},
  note      = {\href{https://doi.org/10.1007/978-1-4757-3849-0}{Chapter~III, Theorem~12.8 and Corollary~12.9}}
}

@article{GJ,
  author  = {Geyer, Wulf-Dieter and Jarden, Moshe},
  title   = {Non-{PAC} fields whose {H}enselian closures
             are separably closed},
  journal = {Math. Res. Lett.},
  volume  = {8},
  number  = {4},
  year    = {2001},
  pages   = {509--519},
  doi     = {10.4310/MRL.2001.v8.n4.a10}
}

@article{Srinivasan,
  author  = {Srinivasan, Padmavathi},
  title   = {A virtually ample field that is not ample},
  journal = {Israel J. Math.},
  volume  = {234},
  number  = {2},
  year    = {2019},
  pages   = {769--776},
  doi     = {10.1007/s11856-019-1934-y},
  eprint  = {1810.05184},
  archivePrefix = {arXiv}
}

@misc{JY,
  author        = {Johnson, Will and Ye, Jinhe},
  title         = {Curve-excluding fields},
  howpublished  = {J. Eur. Math. Soc., \href{https://doi.org/10.4171/JEMS/1630}{published online first}},
  year          = {2025},
  doi           = {10.4171/JEMS/1630},
  eprint        = {2303.06063v2},
  archivePrefix = {arXiv},
  note          = {numbering as in arXiv:2303.06063v2,
                   \href{https://arxiv.org/pdf/2303.06063v2\#page=5}{Proposition~2.5} and
                   \href{https://arxiv.org/pdf/2303.06063v2\#page=15}{Lemma~4.5}}
}

@misc{O,
  author       = {{OpenAI}},
  title        = {{Vojta}'s conjecture and strong {Bombieri--Lang}},
  year         = {2026},
  month        = {11 December},
  url          = {https://github.com/openai/math/blob/0a7d702ba75db81ba09de7600adeefcd637588c1/preprints/Vojtas-conjecture-and-strong-Bombieri-Lang-December-11-2026/paper.pdf},
  howpublished = {\href{https://github.com/openai/math/blob/0a7d702ba75db81ba09de7600adeefcd637588c1/preprints/Vojtas-conjecture-and-strong-Bombieri-Lang-December-11-2026/paper.pdf}{OpenAI Math Release preprint}},
  note         = {\S1.3 and \href{https://github.com/openai/math/blob/0a7d702ba75db81ba09de7600adeefcd637588c1/preprints/Vojtas-conjecture-and-strong-Bombieri-Lang-December-11-2026/build/main.tex\#L6772-L6777}{Theorem~14.1, p.~82}.
                  Source revision \href{https://github.com/openai/math/tree/0a7d702ba75db81ba09de7600adeefcd637588c1}{\texttt{0a7d702ba75d}}}
}

@misc{Stacks,
  author       = {{The Stacks Project Authors}},
  title        = {The {Stacks Project}},
  howpublished = {Tags \href{https://stacks.math.columbia.edu/tag/0579}{0579},
                       \href{https://stacks.math.columbia.edu/tag/055B}{055B},
                       \href{https://stacks.math.columbia.edu/tag/0A1G}{0A1G} and
                       \href{https://stacks.math.columbia.edu/tag/0A1H}{0A1H}},
  url          = {https://stacks.math.columbia.edu/}
}

@article{SY,
      AUTHOR = {Szachniewicz, Micha\l{} and Ye, Jinhe},
     TITLE = {Hyperbolicity and model-complete fields},
   JOURNAL = {Int. Math. Res. Not. IMRN},
  FJOURNAL = {International Mathematics Research Notices. IMRN},
      YEAR = {2025},
    NUMBER = {4},
     PAGES = {Paper No. rnaf019, 21},
      ISSN = {1073-7928,1687-0247},
   MRCLASS = {03C60 (12L12 14G05)},
  MRNUMBER = {4862093},
MRREVIEWER = {David\ A.\ Pierce},
       DOI = {10.1093/imrn/rnaf019},
       URL = {https://doi.org/10.1093/imrn/rnaf019},
}

@article{V,
  author  = {Viehweg, Eckart},
  title   = {{Die Additivit\"at der Kodaira Dimension f\"ur projektive
              Faserr\"aume \"uber Variet\"aten des allgemeinen Typs}},
  journal = {J. Reine Angew. Math.},
  volume  = {330},
  year    = {1982},
  pages   = {132--142},
  doi     = {10.1515/crll.1982.330.132},
  note    = {\href{https://doi.org/10.1515/crll.1982.330.132}{Satz~III}}
}

@article {JTWY,
    AUTHOR = {Johnson, Will and Tran, Chieu-Minh and Walsberg, Erik and Ye,
              Jinhe},
     TITLE = {The \'etale-open topology and the stable fields conjecture},
   JOURNAL = {J. Eur. Math. Soc. (JEMS)},
  FJOURNAL = {Journal of the European Mathematical Society (JEMS)},
    VOLUME = {26},
      YEAR = {2024},
    NUMBER = {10},
     PAGES = {4033--4070},
      ISSN = {1435-9855,1435-9863},
   MRCLASS = {12J10 (12J15 12L12)},
  MRNUMBER = {4768414},
MRREVIEWER = {Ricardo\ Bianconi},
       DOI = {10.4171/jems/1345},
       URL = {https://doi.org/10.4171/jems/1345},
}

@article {Poizat,
    AUTHOR = {Poizat, Bruno},
     TITLE = {Groupes stables, avec types g\'en\'eriques r\'eguliers},
   JOURNAL = {J. Symbolic Logic},
  FJOURNAL = {The Journal of Symbolic Logic},
    VOLUME = {48},
      YEAR = {1983},
    NUMBER = {2},
     PAGES = {339--355},
      ISSN = {0022-4812,1943-5886},
   MRCLASS = {03C60 (03C45 20A15)},
  MRNUMBER = {704088},
MRREVIEWER = {W.\ Hodges},
       DOI = {10.2307/2273551},
       URL = {https://doi.org/10.2307/2273551},
}

@article {Abr,
    AUTHOR = {Abramovich, Dan},
     TITLE = {A high fibered power of a family of varieties of general type
              dominates a variety of general type},
   JOURNAL = {Invent. Math.},
  FJOURNAL = {Inventiones Mathematicae},
    VOLUME = {128},
      YEAR = {1997},
    NUMBER = {3},
     PAGES = {481--494},
      ISSN = {0020-9910,1432-1297},
   MRCLASS = {14J10},
  MRNUMBER = {1452430},
MRREVIEWER = {S\'andor\ J.\ Kov\'acs},
       DOI = {10.1007/s002220050149},
       URL = {https://doi.org/10.1007/s002220050149},
}
\end{document}